\documentclass[11pt]{amsart}
\usepackage{amsmath}    
\usepackage{amsthm}     
\usepackage{amssymb}    
\usepackage{comment}

\usepackage{mathtools}
\usepackage{amsthm}
\usepackage{mathrsfs}
\usepackage{amsfonts}
\usepackage{amstext}
\usepackage{amsmath}
\usepackage{amssymb}
\usepackage{color,xcolor}
\usepackage{bm}
\usepackage{bbm}
\usepackage{graphicx}
\usepackage{xcolor}
\usepackage{comment}

\newtheorem{thm}{Theorem}[section]

\newtheorem{lem}[thm]{Lemma}
\newtheorem{prop}[thm]{Proposition}
\theoremstyle{definition}

\newtheorem{remark}[thm]{Remark}
\newtheorem{rem}[thm]{Remark}

\numberwithin{equation}{section}

\begin{document}
	
	\title{Ascent and Descent of Lie product of Banach space  operators}
	
	\author{ Xiaoshuo Feng, Jinchuan Hou, Xiaofei Qi}
	
	\address[Feng]{School of Mathematics and Statistics, Shanxi University, Taiyuan 030006,  China}

	\address[Hou]{College of Mathematics, Taiyuan University of
		Technology, Taiyuan 030024,  China}
	
	\address[Qi]{School of Mathematics and Statistics, Shanxi University, Taiyuan 030006, China; Key Laboratory of Complex Systems and Data Science of Ministry of Education, Shanxi University, Taiyuan 030006,  China}
	
	\email{xiaoshuofeng0919@163.com; jinchuanhou@aliyun.com;  xiaofeiqisxu@aliyun.com  }
	
	
	\begin{abstract}

		Let $\mathcal X$ be a  real or complex Banach space  with $\dim\mathcal X \geq 3$ and $\mathcal{B}(\mathcal X)$ the Banach algebra of all bounded linear operators acting on $\mathcal X$.
		Denote respectively by $\operatorname{asc}(A)$ and $\operatorname{desc}(A)$ the ascent  and the descent of an operator $A \in \mathcal B(\mathcal X)$.
		In this paper, we first give several properties about the ascent (descent) of  operator matrices and rank $n$ operators, and then   characterize   some special operators by the ascent (descent) of Lie products $[A,B]=AB-BA$
		of $A, B \in \mathcal B(\mathcal X)$. As an application,
		we show that a map $\phi: \mathcal B(\mathcal X) \rightarrow \mathcal B(\mathcal X)$ with range containing all operators of
		$\operatorname{rank} \leq 3$
		satisfies 	$ \operatorname{asc}([A,B]) = \operatorname{asc}( [\phi(A), \phi(B)] )$ (resp. $ \operatorname{desc}([A,B]) = \operatorname{desc}( [\phi(A), \phi(B)])$) for  all $ A, B \in {\mathcal B}(\mathcal{X})$ if and only if $\phi$ has the form $\phi(A)=f(A)\psi(A)+g(A)I$ for all $A\in \mathcal B(\mathcal X)$, where $\psi: \mathcal B(\mathcal X) \rightarrow \mathcal B(\mathcal X)$ is a ring isomorphism or anti-isomorphism, $f, g: \mathcal B(\mathcal X)\to \mathbb F$ are nonlinear functionals with $f(A)\not=0$ for every $A\in \mathcal B(\mathcal X)$. If $\dim \mathcal X=\infty$, the case $\psi$ is a ring anti-isomorphism does not occur for ascent preservers; while for descent preservers, the case $\psi$ is a ring anti-isomorphism occurs only when $\mathcal X$ is reflexive and  $\operatorname{desc}(C) = \operatorname{desc}(C^*)$ for every commutator $C\in\mathcal B(\mathcal X)$.
	\end{abstract}
	\maketitle

	\section{Introduction}
	
	Let $\mathcal X$ be any Banach space over the real field $\mathbb R$ or the complex field $\mathbb C$ and $\mathcal B(\mathcal X)$  the algebra of all bounded linear operators on  $\mathcal X$.
	For an operator  $A \in \mathcal B(\mathcal X)$, write $\operatorname{ker}(A)$ for its kernel and $\operatorname{ran}(A)$
	for its range. Recall that the  ascent  and descent of $A$
	are  defined respectively by
	$$\operatorname{asc}(A) = \inf\{ n \in \mathbb{N} \cup \{0\} \colon  \operatorname{ker}(A^n) = \operatorname{ker}(A^{n+1}) \} $$and
	$$\operatorname{desc}(A) = \inf\{ n \in \mathbb{N} \cup \{0\} \colon  \operatorname{ran}(A^n) = \operatorname{ran}(A^{n+1}) \},$$
	where  the infimum over the empty set is taken to be infinite (\cite{DCL1980,VM2007}).
	The ascent and the descent  were introduced by F. Riesz in \cite{FR1918}, which are fundamental invariants in operator theory and have applications in many research areas, such as spectral decomposition,  the single-valued extension property,   Weyl-type theorems and the stability theory of semi Fredholm operators (for example, see \cite{PA2004,PA2018,SG2002,DCL1970,AET1966}).

	In recent years, there has been considerable interest in studying maps leaving invariant
	the ascent and descent of operators on operator algebras.
	Bendaoud and Sarih in \cite{MB2009} showed that a surjective additive map $\phi $ from $ \mathcal B(\mathcal X)$ onto $ \mathcal B(\mathcal Y)$  (here, $\mathcal X$ and $\mathcal Y$ are infinite-dimensional complex Banach spaces) satisfies $\operatorname{asc}(A) = \operatorname{asc}(\phi(A))$ (resp. $\operatorname{desc}(A) = \operatorname{desc}(\phi(A))$) for all $A\in\mathcal B(\mathcal X)$ if and only if $\phi$ is  a scalar multiple  of a ring isomorphism (resp. a ring isomorphism or an anti-ring isomorphism).
	Hosseinzadeh and Petek discussed  all  surjective maps   on $ \mathcal B(\mathcal X)$ with $ \dim\mathcal X\geq 3 $ preserving the ascent (descent) of operator product $AB$ and   surjective maps preserving the ascent (descent) of Jordan semi-triple product $ABA$ in \cite{RH2023, RH2024}, and obtained the  concrete forms of such maps.  Recently, Marzouki and Souilash in \cite{RM2026}  refined   the result  for  the infinite-dimensional complex Banach space case in \cite{RH2023} by  weakening the surjectivity of maps to only containing all   operators of rank $\leq2$  in the range.   Feng, Qi, Xu and Hou \cite{XF2026} gave a complete description of all maps with  range containing all operators of rank $\le 3$ on $\mathcal B(X)$ preserving the ascent (descent) of the Jordan product $AB+BA$.
	For other related results, the readers can refer to \cite{MM2014, MMV2014,  MO2019,   WJS2020} and the references therein. These results reveal that the ascent and the decent are invariants which determine the ring structure of maps on $\mathcal B(\mathcal X)$ to some extent.
	
	Let $\mathcal A$ be a ring.  The Lie product of any $A,B\in\mathcal A$  is defined by $[A,B]=AB-BA$, which is also called a commutator. This product plays
	an important role in many research topics  (see \cite{ GD2007, JH2016,  ZZ2008} and the references therein). However,   there are no works to discuss  the properties of ascent and the decent of  Lie products of operators in $\mathcal B(\mathcal X)$. This is  the  main purpose of the present paper.  Specifically, we discuss the features for the ascent and the descent of skew-diagonal operator matrices and rank $n$
	operators (Section 2), and describe features of certain special operators via the ascent (descent) of Lie products (Section 3). As an application of the results in Sections 2-3, we give a complete characterization of all maps $\phi$ on $\mathcal B(\mathcal X)$  with range containing all operators of rank $\leq 3$ which satisfy the condition $\operatorname{asc}([\phi(A),\phi(B)])=\operatorname{asc}([A,B])$ (resp. $\operatorname{desc}([\phi(A),\phi(B)])=\operatorname{desc}([A,B])$) for all $A,B\in\mathcal B(\mathcal X)$ (Section 4).
	
	We close this section by fixing some notions and notations.
	In this paper, if there is no special illustration,  $\mathcal{X}$ denotes any Banach space over the  real or complex field $\mathbb F$ with $\dim\mathcal X\geq 3$ and $\mathcal X^*$ is its  dual space.
	Let $\mathcal{P}_1(\mathcal{X})$ be the set of all rank one idempotent operators,  $\mathcal{N}_1(\mathcal{X})$  the set of all rank one nilpotent operators,  $\mathcal{F}_1(\mathcal{X})$  the set of all rank one operators and $\mathcal{F}(\mathcal{X})$ the set of all finite operators in $\mathcal{B}(\mathcal{X})$.
	 As usual, $I$ stands for the identity operator on $\mathcal X$.
For each
integer $n\geq2$, $\mathcal F_n(\mathcal X)$ denotes
the set $\{T\in\mathcal B(\mathcal X):
\operatorname{rank}(T)\leq n\}$.
For subsets $\mathcal M\subseteq\mathcal X$ and
$\mathcal N\subseteq\mathcal X^*$, the corresponding
annihilators are denoted by
$\mathcal M^\perp=\{f\in\mathcal X^*:
f(x)=0\text{ for all }x\in\mathcal M\}$ and
${}^\perp\mathcal N=\{x\in\mathcal X:
f(x)=0\text{ for all }f\in\mathcal N\}$.
If $\mathcal X$ is finite-dimensional, say
$\dim\mathcal X=n$, a fixed basis identifies
$\mathcal X$ with $\mathbb F^n$ and
$\mathcal B(\mathcal X)$ with $\mathcal M_n(\mathbb F)$.
The standard basis vectors of $\mathbb F^n$ are
denoted by $e_1,\ldots,e_n$. The matrix unit whose
$(i,j)$-th entry is $1$ and whose remaining entries
are zero is denoted by $E_{ij}$.
For $\lambda\in\mathbb F$ and a positive integer $k$,
$J_k(\lambda)$ denotes the Jordan block
$\lambda I_k+N_k$, where $I_k$ is the identity matrix
of order $k$ and $N_k=\sum_{r=1}^{k-1}E_{r,r+1}$.
Finally, $\operatorname{diag}(a_1,\ldots,a_d)$
stands for the diagonal matrix with diagonal entries
$a_1,\ldots,a_d$ and
$\operatorname{diag}(A_1,\ldots,A_m)$ denotes
the block diagonal matrix with diagonal blocks
$A_1,\ldots,A_m$.

	\section{Properties of the  ascent  and the descent}

	In this section, we  present some useful properties about the ascent and the descent of bounded linear operators.
	
	The first two propositions summarize several properties of the  ascent and the descent those will be used frequently in this paper.
	
	\begin{prop}[\cite{PA2004, RH1988, RH2023, VM2007, AET1966}]  \label{p1}
		Assume that $A \in \mathcal B(\mathcal X)$. Then the following statements  hold.

		{\rm (1)} $\operatorname{asc}(kA) =\operatorname{asc}(A)$ and $\operatorname{desc}(kA) =\operatorname{desc}(A)$ for all $k \in \mathbb F^*=\mathbb F\setminus \{0\}$.
		
		{\rm (2)}  $\operatorname{asc}(A) =\operatorname{asc}(T^{-1}AT)$ and $\operatorname{desc}(A) =\operatorname{desc}(T^{-1}AT)$  for all invertible operators $T\in\mathcal B(\mathcal X)$.

		{\rm (3)} $A$  is injective   $\Leftrightarrow \operatorname{asc}(A) = 0 \Leftrightarrow \operatorname{asc}(A^2) = 0$; $A$ is surjective $\Leftrightarrow \operatorname {desc}(A)=0\Leftrightarrow  \operatorname {desc}(A^2)=0$.

		{\rm (4)} If $A = A_1 \oplus A_2$, then
		$\operatorname{asc}(A) = \max\{\operatorname{asc}(A_1), \operatorname{asc}(A_2)\}$ and $\operatorname{desc}(A) = \max\{\operatorname{desc}(A_1),\\ \operatorname{desc}(A_2)\}$.
		
		{\rm (5)} If $\operatorname{asc}(A) < \infty$ and $\operatorname{desc}(A) < \infty$, then $\operatorname{asc}(A) = \operatorname{desc}(A)$ and $\mathcal X$ has a space decomposition  $\mathcal X=\operatorname{ker}(A^{\operatorname{asc}(A)})\oplus\operatorname{ran}(A^{\operatorname{asc}(A)})$.
		
		{\rm (6)} If $A$ is a $k$-nilpotent operator, then $\operatorname{asc}(A) = \operatorname{desc}(A)= k$.
		
		{\rm (7)} If  $A = x \otimes f $ is of rank one, then $\operatorname {asc}(A)=\operatorname{desc}(A)  \in\{1,2\}$;  and moreover,  $A \in \mathcal N_1(\mathcal{X}) \Leftrightarrow \operatorname{asc}(A) =2\Leftrightarrow\operatorname{desc}(A)= 2$.

		{\rm (8)} If $n\in\mathbb N$ is arbitrary then
		$$ \operatorname{asc}(A)\leq k \Leftrightarrow \operatorname{ker} (A^n)\cap\operatorname{ran} (A^k)=\{0\}
		$$
		and
		$$  \operatorname{desc} (A)\leq k \Leftrightarrow \operatorname{ker} (A^k)+\operatorname{ran} (A^n)=\mathcal X.
		$$
		
	\end{prop}

The following propositions concern the ascent and descent
of an upper triangular block operator matrix and their
relations to those of its diagonal blocks.
These inequalities were posed in
\cite[Problem 7, p.~293]{DCL1980}.
Since the left-hand inequalities were established in
\cite{XF2026}, it remains only to prove the right-hand
inequalities.

\begin{prop}\label{op ma}
			Assume that $\mathcal X,\mathcal Y$ be Banach spaces  of any dimensions and let
			$$
			S=\begin{pmatrix}
				A&B\\
				0&C
			\end{pmatrix}\in\mathcal B(\mathcal X\oplus\mathcal Y),
			$$
			where $A\in\mathcal B(\mathcal X)$, $B\in\mathcal B(\mathcal Y,\mathcal X)$
			and $C\in\mathcal B(\mathcal Y)$. Then
			$$
			\operatorname{asc}(A)\leq \operatorname{asc}(S)
			\leq \operatorname{asc}(A)+\operatorname{asc}(C).
			$$
	\end{prop}
	
	\begin{proof}

In view of \cite{XF2026}, it remains only to prove that
$\operatorname{asc}(S)
\leq \operatorname{asc}(A)+\operatorname{asc}(C)$.

If either $\operatorname{asc}(A)$ or $\operatorname{asc}(C)$
is infinite, the inequality is immediate. Hence, we may assume
that $n=\operatorname{asc}(A)<\infty$ and
$m=\operatorname{asc}(C)<\infty$.

	Let
	$\begin{pmatrix}x\\y\end{pmatrix}
	\in\operatorname{ker} (S^{n+m+1})$.
	Then $C^{n+m+1}y=0$. Since
	$\operatorname{ker} (C^{m+k})=\operatorname{ker} (C^m)$ for every $k\geq0$,
	we obtain $C^my=0$. Thus one gets
	\[
	S^m\begin{pmatrix}x\\y\end{pmatrix}
	=\begin{pmatrix}u\\0\end{pmatrix}
	\]
	for some $u\in\mathcal X$. It follows that
	\[
	0=S^{n+m+1}\begin{pmatrix}x\\y\end{pmatrix}
	=S^{n+1}\begin{pmatrix}u\\0\end{pmatrix}
	=\begin{pmatrix}A^{n+1}u\\0\end{pmatrix}.
	\]
	Since $\operatorname{asc}(A)=n$, we have
	$A^nu=0$, and hence
	\[
	S^{n+m}\begin{pmatrix}x\\y\end{pmatrix}
	=S^n\begin{pmatrix}u\\0\end{pmatrix}
	=\begin{pmatrix}A^nu\\0\end{pmatrix}
	=0.
	\]
	Therefore
	$\operatorname{ker}(S^{n+m+1})=\operatorname{ker}(S^{n+m})$, which gives
	\[
	\operatorname{asc}(S)\leq n+m
	=\operatorname{asc}(A)+\operatorname{asc}(C).
	\]
	\end{proof}

	\begin{prop}\label{op ma descent}
		Assume that $\mathcal X,\mathcal Y$ be Banach spaces  of any dimensions and let
		$$
		S=\begin{pmatrix}
			A&B\\
			0&C
		\end{pmatrix}\in\mathcal B(\mathcal X\oplus\mathcal Y),
		$$
		where $A\in\mathcal B(\mathcal X)$, $B\in\mathcal B(\mathcal Y,\mathcal X)$ and $C\in\mathcal B(\mathcal Y)$. Then
		$$
		\operatorname{desc}(C)\le \operatorname{desc}(S)\le \operatorname{desc}(A)+\operatorname{desc}(C).
		$$
	\end{prop}

	\begin{proof}
By \cite{XF2026}, it remains to establish
$\operatorname{desc}(S)
\leq \operatorname{desc}(A)+\operatorname{desc}(C)$.

If $ \operatorname{desc}(A)=\infty$ or $ \operatorname{desc}(C)=\infty$,  the inequality holds trivially.
Then we may assume
$n=\operatorname{desc}(A)<\infty$ and
$m=\operatorname{desc}(C)<\infty$.

		Let
		$\begin{pmatrix}x\\y\end{pmatrix}\in\mathcal X\oplus\mathcal Y$.
		Since
		$\operatorname{ran}(C^m)=\operatorname{ran}(C^{m+1})$,
		there exists $z\in\mathcal Y$ such that
		$C^my=C^{m+1}z$. Consequently, for some
		$w\in\mathcal X$, we have
		\[
		S^m\begin{pmatrix}x\\y\end{pmatrix}
		-S^{m+1}\begin{pmatrix}0\\z\end{pmatrix}
		=\begin{pmatrix}w\\0\end{pmatrix}.
		\]
		Applying $S^n$ to both sides yields
		\[
		S^{n+m}\begin{pmatrix}x\\y\end{pmatrix}
		-S^{n+m+1}\begin{pmatrix}0\\z\end{pmatrix}
		=\begin{pmatrix}A^nw\\0\end{pmatrix}.
		\]
		Since
		$\operatorname{ran}(A^n)=\operatorname{ran}(A^{n+m+1})$,
		there exists $u\in\mathcal X$ such that
		$A^nw=A^{n+m+1}u$. Then
		\[
		S^{n+m}\begin{pmatrix}x\\y\end{pmatrix}
		=S^{n+m+1}\begin{pmatrix}u\\z\end{pmatrix}.
		\]
		Therefore
		$\operatorname{ran}(S^{n+m})
		=\operatorname{ran}(S^{n+m+1})$, and so
		\[
		\operatorname{desc}(S)
		\leq n+m
		=\operatorname{desc}(A)+\operatorname{desc}(C).
		\]
		This completes the proof.
	\end{proof}

	For skew-diagonal operator matrices, we have the following result.
	
	\begin{prop}\label{S}
		Assume that $S =\begin{pmatrix}
			0 & A\\
			A & 0
		\end{pmatrix}\in\mathcal B(\mathcal X\oplus\mathcal X)$ with $ A \in \mathcal B(\mathcal X).$
		Then $\operatorname{asc}(S)=\operatorname{asc}(A)$ and $\operatorname{desc}(S)=\operatorname{desc}(A)$.
	\end{prop}
	
	\begin{proof}
		For $U = \frac{1}{\sqrt{2}} \begin{pmatrix}
			I & I \\
			I & -I
		\end{pmatrix}\in\mathcal B(\mathcal X\oplus\mathcal X)
		$, a	direct computation yields
		\[
		USU^{-1}=
		\frac{1}{\sqrt{2}} \begin{pmatrix}
			I & I \\
			I & -I
		\end{pmatrix}
		\begin{pmatrix}
			0 & A\\
			A & 0
		\end{pmatrix}
		\frac{1}{\sqrt{2}} \begin{pmatrix}
			I & I \\
			I & -I
		\end{pmatrix}
		=\begin{pmatrix}
			A & 0\\
			0 & -A
		\end{pmatrix}.
		\]
		It follows from Proposition \ref{p1}(2) and (4)  that $\operatorname{asc}(S)=\operatorname{asc}(A)$ and $\operatorname{desc}(S)=\operatorname{desc}(A)$.
	\end{proof}
	
The ascent of rank-two operators was characterized in
\cite[Proposition~3.1]{XF2026}.
The following proposition extends this characterization
to operators of arbitrary finite rank.
	
	\begin{prop}\label{rankn}
		Let $n>1$ be a positive integer. Assume that $\dim\mathcal{X} > n$ and $A \in \mathcal{B}(\mathcal{X})$ with $\operatorname{rank}(A)=n$. Then the following statements hold.
		
		{\rm (1)} $\operatorname{asc}(A)\in\{1,2,\dots,n+1\}$.
		
		{\rm (2)} $\operatorname{asc}(A)=1\Leftrightarrow \operatorname{rank}(A^2)=n$.

		{\rm (3)} For every $k$ with $2\le k\le n$, we have
		$$\operatorname{asc}(A)=k \Leftrightarrow
		\operatorname{rank}(A^{k-1})>\operatorname{rank}(A^k)=\operatorname{rank}(A^{k+1}).$$
		
		{\rm (4)} $\operatorname{asc}(A)=n+1\Leftrightarrow\operatorname{rank}(A^n)=1$ and $A^{n+1}=0$.
		
	\end{prop}
	
	\begin{proof} Assume that $A \in \mathcal{B}(\mathcal{X})$ with $\operatorname{rank}(A)=n$.  Then $1\leq \operatorname{asc}(A)< \infty.$
		
		(1): As  $\dim \mathcal X >n$,  $A$ is neither injective nor surjective.
		By the definitions of the ascent and the descent and Proposition \ref{p1}(5) , one gets
		\begin{align}\label{a}
			\operatorname{asc}(A)=\operatorname{desc}(A)=\min\{k\ge1 : \operatorname{rank}(A^k)=\operatorname{rank}(A^{k+1})\}.
		\end{align}
		If $\operatorname{asc}(A) \ge n+2$, then $\operatorname{rank}(A) > \operatorname{rank}(A^2) > \dots > \operatorname{rank}(A^{n+1})$.
		This implies  $\operatorname{rank}(A^{n+1})=0$, and so  $\operatorname{asc}(A)=n+1$, a contradiction.
		Hence $\operatorname{asc}(A) \in \{1,2,\dots,n+1\}$.

		(2) and (3): These  are obvious by Eq.\eqref{a}.
		
		(4): If $\operatorname{asc}(A)=n+1$, then
		$\operatorname{rank}(A^i)>\operatorname{rank}(A^{i+1})$ for $i=1,\dots,n$ and
		$\operatorname{rank}(A^{n+1})=\operatorname{rank}(A^{n+2})$.    It follows that
		$\operatorname{rank}(A^i)=n+1-i$ for $i=1,2,\cdots,n+1$.
		That is, $\operatorname{rank}(A^n)=1$ and $A^{n+1}=0$.
		
		If $\operatorname{rank}(A^n)=1$ and $A^{n+1}=0$, then  $A$ is a $(n+1)$-nilpotent operator. So  $\operatorname{asc}(A) = n+1$ by Proposition \ref{p1}(6).
		
		The proof is finished.
	\end{proof}

	We next characterize the ascent of the Lie product
	$[A,x\otimes f]$, where $A\in\mathcal B(\mathcal X)$
	and $x\otimes f$ is a rank-one operator.

	\begin{prop}\label{RP1}
		Assume that $A, x \otimes f \in \mathcal B(\mathcal X)$. Then  $\operatorname{asc}([A,x \otimes f])\in\{1,2,3\}$. Moreover,   if  $ x\otimes f\in \mathbb F^* \mathcal P_1(\mathcal X)$,  then we have
		
		{\rm (1)}    $\operatorname{asc}([A,x \otimes f]) = 1\Leftrightarrow \ [A,x \otimes f]=0 \text{ or } \operatorname{rank}([A,x \otimes f]^2)=2$,

		{\rm (2)} $\operatorname{asc}([A,x \otimes f]) = 2\Leftrightarrow \  \operatorname{rank}([A,x \otimes f])=1$,
		
		{\rm (3)} $\operatorname{asc}([A,x \otimes f]) = 3\Leftrightarrow \operatorname{rank}([A,x \otimes f])=2 \text{ and } \operatorname{rank}([A,x \otimes f]^2)=1$;\\
		and if
		$x \otimes f \in \mathcal N_1(\mathcal X)$,  then we have
		
		{\rm (1$'$)} $\operatorname{asc}([A,x \otimes f]) =1\Leftrightarrow$ either $[A,x \otimes f]=0$ or $ f(Ax) \neq 0 $,
		
		{\rm (2$'$)} $\operatorname{asc}([A,x \otimes f]) =2\Leftrightarrow [A,x \otimes f]\not= 0$ and $f(Ax)=f(A^2 x)=0$,
		
		{\rm (3$'$)} $\operatorname{asc}([A,x \otimes f]) =3\Leftrightarrow f(Ax)=0$ and $f(A^2 x) \neq 0$.
		\end{prop}

	\begin{proof}
		For any $A\in \mathcal B(\mathcal X)$ and $x\otimes f\in \mathcal B(\mathcal X)$,  as  rank($[A,x \otimes f ])\leq 2$,  by Proposition \ref{rankn}, we have $\operatorname{asc}([A,x \otimes f])\in\{1,2,3\}$.
		Note that
		\begin{align}\label{A2}
			[A,x \otimes f]^2
			=&(f(Ax)Ax -f(A^2x)x )\otimes f + (f(Ax)x-f(x)Ax ) \otimes A^*f
		\end{align}
		and \begin{align}\label{A3}
			[A,x \otimes f]^3
			= (f^2(Ax)- f(x)f(A^2x))[A,x \otimes f].
		\end{align}
		
		Suppose first that $x \otimes f \in \mathbb F^* \mathcal P_1(\mathcal X)$.

 (1): Obvious by Proposition \ref{p1} and \ref{rankn}.
		
		(2):
		Assume first that $\operatorname{rank}([A,x \otimes f])=1$. Then either $Ax = \lambda x$ or $A^*f = \mu f$ for some $\lambda, \mu \in \mathbb{F}$ with $\lambda \neq \mu$. In any case, $[A, x \otimes f] \in \mathcal N_1(\mathcal X)$. This and Proposition~\ref{p1}(7) yield $\operatorname{asc}([A,x \otimes f]) = 2$.
		
		Conversely, suppose $\operatorname{asc}([A, x \otimes f]) = 2$. Obviously, $[A, x \otimes f] \neq 0$.   If  $\operatorname{rank}([A, x \otimes f])=2$, then both $\{Ax, x\}$ and $\{A^*f, f\}$ are linearly independent.
		Thus, by  Eq.\eqref{A2},  one has
		$[A, x \otimes f]^2 \neq 0$; and by Eq.\eqref{A3}, one gets  $ \operatorname{rank}([A, x \otimes f]^3)=0 \text{ or } 2$.
		Howeover, by Proposition \ref{rankn},
		$\operatorname{rank}([A, x \otimes f])>\operatorname{rank}([A, x \otimes f]^2)=\operatorname{rank}([A, x \otimes f]^3)$,
		which  is impossible. So  $\operatorname{rank}([A, x \otimes f]) =1$.
		
		(3): 	If  $\operatorname{rank}([A, x \otimes f]) = 2$ and $\operatorname{rank}([A, x \otimes f]^2)=1$, 
		by Eq.\eqref{A2}, there exists some $\alpha \in \mathbb{F}$ such that
		$$f(Ax)Ax - f(A^2x)x = \alpha \big(f(x)Ax - f(Ax)x\big).$$
		Since $Ax$ and $x$ are linearly independent, the above equation implies $f(A^2x)=\alpha f(Ax)$ and $f(Ax)=\alpha f(x)$. Substituting these into Eq.\eqref{A3}  gives $[A, x \otimes f]^3=0$. By  Proposition \ref{rankn}(4), one gets $\operatorname{asc}([A, x \otimes f]) = 3$.
		
		Now, assume that $\operatorname{asc}([A, x \otimes f]) = 3$. It is clear that $[A, x \otimes f]\not=0$, and that $\operatorname{rank}([A, x \otimes f]) = 2$ by Proposition \ref{p1}(7).
		In addition, by  Proposition~\ref{rankn}(3), one has  $\operatorname{rank}([A, x \otimes f]^2) = 1$.

		For the statement (1), it follows directly from the statements (2) and (3).

		Next, suppose  $ x \otimes f \in \mathcal N_1(\mathcal X)$.  It still suffices to prove the statements (2$'$) and (3$'$).

		(2$'$): Suppose  that  $\operatorname{asc}([A, x \otimes f]) =2$.  Clearly,  $[A, x \otimes f] \neq 0$.
		If $\operatorname{rank}([A, x \otimes f])=1$, then $[A, x \otimes f] \in \mathcal N_1(\mathcal X)$, and a direct verification gives $f(Ax)=f(A^2x)=0$.
		If $\operatorname{rank}([A,x \otimes f])=2$,  by Proposition \ref{rankn}(3),  one obtains that either
		$[A, x \otimes f]^2=0$ or
		$\operatorname{rank}([A, x \otimes f]^2) =\operatorname{rank}([A, x \otimes f]^3)=1$. Combining these and Eqs.\eqref{A2}-\eqref{A3} gives $f(Ax) = f(A^2 x) = 0$.
		
		Conversely,  if $[A, x \otimes f] \neq 0$ and $f(Ax) = f(A^2 x) = 0$, then by Eq.\eqref{A2}, one gets  $[A, x \otimes f]^2 = 0$, and so $\operatorname{asc}([A, x \otimes f]) = 2$.

		(3$'$): If $\operatorname{asc}([A,x \otimes f]) =3 $, by Proposition \ref{rankn}(4), one achieves
		$\operatorname{rank}([A,x \otimes f]) =2$, $[A,x \otimes f]^2 \neq 0$  and   $[A,x\otimes f]^3=0.$
		It follows from Eqs.\eqref{A2}-\eqref{A3} that $f(Ax)=0$ and  $f(A^2 x) \neq 0$.
		
		If $f(Ax) = 0$ and $f(A^2 x) \neq 0$, by Eqs.\eqref{A2}-\eqref{A3}, one shows that $[A, x \otimes f]^2 \neq 0$ and $[A, x \otimes f]^3 = 0$, which implies $\operatorname{asc}([A, x \otimes f]) = 3$.
		
		The proof is completed.
	\end{proof}

	As a consequence of   Proposition \ref{RP1}, the next proposition reveals that  the ascent  of Lie product of  rank one operators and rank one nilpotent operators is 1 or 2.

	\begin{prop}\label{two1}
		Assume that   $A \in \mathcal N_1(\mathcal{X})$ and $T \in \mathcal F_1(\mathcal{X})$. Then  $\operatorname{asc}([A,T]) \in \{1,2\} $.
	\end{prop}
	\begin{proof}
		Assume that  $A = x \otimes f $ and  $T = y \otimes g $ with $x,y\in \mathcal X$, $f,g\in\mathcal X^*$ and  $f(x) = 0$. As $\operatorname{rank}([x\otimes f,y\otimes g])\le 2$,
		we have $\operatorname{asc}([x\otimes f,y\otimes g])=\operatorname{desc}([x\otimes f,y\otimes g])$.
		
		If $\operatorname{rank}([x\otimes f,y\otimes g]) \leq1$, then  $\operatorname{asc}([x\otimes f,y\otimes g]) \in \{1,2\}$ by Proposition~\ref{p1} and the fact $\operatorname{asc}(0)=1$.

		If $\operatorname{rank}([x\otimes f,y\otimes g])=2$, then  $f(y)\not=0$, $ g(x)\not=0$ and  $\operatorname{asc}([x\otimes f,y\otimes g]) \in\{1,2,3\}$.
		If $\operatorname{asc}([x\otimes f,y\otimes g]) = 3$,
		Proposition~\ref{RP1} yields
		$g(x)f(y)=0$ and $g(x)g(y)f(y)\neq 0$, a contradiction. So $\operatorname{asc}([x\otimes f,y\otimes g]) \in\{1,2\}$.
		
		The proof is finished.
	\end{proof}

\begin{prop}\label{2.9}
	Assume that $A\in\mathcal B(\mathcal X)$ with
	$\operatorname{desc}(A)=n<\infty$.
	If $\operatorname{ran}(A^n)$ is not closed, then
	$\mathcal X=\operatorname{ran}(A^n)+\ker(A^n)$
	and
	$\operatorname{asc}(A)
	=\operatorname{desc}(A^*)=\infty$.
	\end{prop}

	\begin{proof}
		By Proposition \ref{p1}(8), we only need to check $\operatorname{asc}(A)=\infty=\operatorname{desc} (A^*)$. If  $\operatorname{asc} (A)<\infty$, then  $\operatorname{asc} (A)=\operatorname{desc}(A)=n$, $\mathcal X=\operatorname{ker} (A^n)\oplus \operatorname{ran}(A^n)$ and $\operatorname{ran}(A^n)$ is closed, contradicting to the assumption. It follows that $\operatorname{ker}(A^k) \subsetneq \operatorname{ker} (A^{k+1})$ for all $k\geq 1$. As $^\perp \operatorname{ran}((A^k)^*)=\operatorname{ker} (A^k) $, we see that $\operatorname{ran} ((A^k)^*)\supsetneq \operatorname{ran} ((A^{k+1})^*)$ and thus $\operatorname{desc} (A^*)=\infty$.
	\end{proof}
	
	\begin{prop}\label{2.10}
		Assume that   $A \in \mathcal B(\mathcal{X})$. If $\operatorname{desc}(A)=n<\infty$ and $\dim \operatorname{ker} (A^n)<\infty$,  then $\operatorname{ran} (A^n)$ is closed.
	\end{prop}	
	
	\begin{proof}
		Assume that the range of $A^n$ is not closed. As  $\operatorname{desc}(A)=n<\infty$, by Proposition \ref{p1}, we have $\mathcal X=\operatorname{ran} (A^n)+\operatorname{ker} (A^n)$.  Since $\operatorname{ker} (A^n)$ is finite dimensional.
		$\operatorname{ker} (A^n)=\mathcal M_0\oplus  \operatorname{ker}(A^n)\cap \operatorname{ran} (A^n)$ and $\operatorname{ran} (A^n)=\operatorname{ker} (A^n)\cap \operatorname{ran} (A^n)\oplus \mathcal M$.
		Then we get $\mathcal X=\mathcal M_0\oplus \operatorname{ran} (A^n)$.
		But, by \cite{ES2011}, this is impossible because $\operatorname{ran}(A^n)$ is an operator range that is not closed.
	\end{proof}

	\begin{prop}\label{2.12}
		Assume that   $A \in \mathcal B(\mathcal{X})$ has  non-closed dense range.   If $\dim\operatorname{ker} (A)<\infty$, then $\operatorname{desc} (A)=\infty=\operatorname{desc}(A^*)$.
	\end{prop}

\begin{proof}
	Since $\operatorname{ran}(A)$ is dense and not closed,
	$\operatorname{ran}(A^k)$ is dense and not closed
	for every $k\geq1$.
	If $\operatorname{desc}(A)=n<\infty$, then
	$\dim\operatorname{ker}(A^n)\leq n\dim\operatorname{ker}(A)<\infty$.
	By Proposition~\ref{2.10},
	$\operatorname{ran}(A^n)$ is closed, a contradiction.
	Hence $\operatorname{desc}(A)=\infty$.
	
Since $\operatorname{ran}(A)$ is dense,
$A^*$ is injective, and thus
$\operatorname{asc}(A^*)=0$.
If $\operatorname{desc}(A^*)<\infty$, then
$\operatorname{asc}(A^*)=\operatorname{desc}(A^*)=0$,
which implies that $A^*$ is invertible.
By the closed range theorem,
$\operatorname{ran}(A)$ is closed, a contradiction.
Therefore,
$\operatorname{desc}(A^*)=\infty
=\operatorname{desc}(A)$.
\end{proof}

\begin{prop}\label{2.13}
Assume that $A\in\mathcal B(\mathcal X)$ and $k\geq1$.
If $\operatorname{ker}(A)\cap\operatorname{ran}(A^k)=\{0\}$ and
$\operatorname{ran}(A^k)$ is not closed, then
$\operatorname{desc}(A)=\infty$,
$\operatorname{ran}(A^n)$ is not closed for every
$n\geq k$ and
$\overline{\operatorname{ran}((A^*)^n)}
=\overline{\operatorname{ran}((A^*)^{n+1})}$
under wk$^*$-topology.
Moreover, if
$\overline{\operatorname{ran}(A^{n+1})}
=\overline{\operatorname{ran}(A^n)}$
for some $n\geq k$, then
$\operatorname{desc}(A^*)=\infty$.
\end{prop}

\begin{proof}
	
By Proposition~\ref{p1}(8),
$\operatorname{asc}(A)\leq k<\infty$.
If $\operatorname{desc}(A)<\infty$, then
$\operatorname{asc}(A)=\operatorname{desc}(A)\leq k$,
which implies that $\operatorname{ran}(A^k)$ is closed,
a contradiction. Hence $\operatorname{desc}(A)=\infty$.

Next, suppose that $\operatorname{ran}(A^n)$ is closed
for some $n>k$. Since $\operatorname{asc}(A)\leq k$,
we have $\operatorname{ker}(A^n)=\operatorname{ker}(A^k)$.
By \cite{LU1986},
there exists $c>0$ such that
$$
c\,{\rm dist}(x,\operatorname{ker}(A^k))
\leq\|A^nx\|
\leq\|A\|^{n-k}\|A^kx\|
$$
for all $x\in\mathcal X$.
It follows that $\operatorname{ran}(A^k)$ is closed,
again a contradiction. Therefore
$\operatorname{ran}(A^n)$ is not closed for every
$n\geq k$. Moreover, since
$\operatorname{ker}(A)\cap\operatorname{ran}(A^k)=\{0\}$, one gets
$\operatorname{ker}(A^n)=\operatorname{ker}(A^{n+1})$
for $n\geq k$ by Proposition~\ref{p1}(8).
Then we obtain
$$
\overline{\operatorname{ran}((A^*)^n)}
=(\operatorname{ker}(A^n))^\perp
=(\operatorname{ker}(A^{n+1}))^\perp
=\overline{\operatorname{ran}((A^*)^{n+1})}
$$
under wk$^*$-topology.

Finally, suppose that
$\overline{\operatorname{ran}(A^{n+1})}
=\overline{\operatorname{ran}(A^n)}$
for some $n\geq k$. Then
$\operatorname{ker}((A^*)^{n+1})=\operatorname{ker}((A^*)^n)$,
and hence $\operatorname{asc}(A^*)\leq n<\infty$.
If $\operatorname{desc}(A^*)<\infty$, then
$\operatorname{asc}(A^*)=\operatorname{desc}(A^*)<\infty$,
which implies that $\operatorname{ran}((A^*)^m)$
is closed for all sufficiently large $m$.
By the closed range theorem,
$\operatorname{ran}(A^m)$ is also closed
for all sufficiently large $m$,
a contradiction. Thus
$\operatorname{desc}(A^*)=\infty$.
\end{proof}

	\begin{prop}\label{2.14}
		Assume that $\mathcal X$ is an infinite-dimensional
		Banach space. If $A\in\mathcal B(\mathcal X)$
		is a compact operator, then
		${\rm desc}(A^*)={\rm desc}(A)$.
	\end{prop}
	
	\begin{proof}
Suppose first that $\operatorname{desc}(A)=n<\infty$.
Since a compact operator cannot be surjective
on an infinite-dimensional Banach space,
we have $n\geq1$.
By Proposition~\ref{p1}(8), one gets
$\mathcal X=\operatorname{ker}(A^n)+\operatorname{ran}(A^n)$.
Let $Q:\mathcal X\to\mathcal X/\operatorname{ker}(A^n)$
be the quotient map and define
$T:\mathcal X/\operatorname{ker}(A^n)\to
\mathcal X/\operatorname{ker}(A^n)$ by
$T(x+\operatorname{ker}(A^n))
=A^nx+\operatorname{ker}(A^n)$.
Then $T$ is  a surjective bounded linear operator.
It follows that $TQx=QA^nx$ holds for all $x\in\mathcal X$.
As $TQ$ is surjective and $QA^n$ is compact,
$TQ=QA^n$ is of finite rank.
This lead to that $Q$ is of finite rank and thus
$\operatorname{ker}(A^n)$ is finite codimensional.
Consequently,
it follows from $\dim\mathcal X/\operatorname{ker}(A^n)=m<\infty$
that $\operatorname{ker}(A^r)=\operatorname{ker}(A^{r+1})$
for some $n\leq r\leq n+m$, and thus
$\operatorname{asc}(A)<\infty$.
Then
$\operatorname{asc}(A)=\operatorname{desc}(A)=n$, and so
$\mathcal X=\operatorname{ker}(A^n)\oplus\operatorname{ran}(A^n)$.
Since $\mathcal X=\operatorname{ker}(A^n)\oplus\operatorname{ran}(A^n)$,
we may write $A=N\oplus U$, where $N$ is an
$n$-nilpotent operator and $U$ is invertible.
Thus, one gets $A^*=U^*\oplus N^*$, where $U^*$
is invertible and $N^*$ is $n$-nilpotent.
By Proposition~\ref{p1}(3), (4) and (6), we obtain
$\operatorname{desc}(A^*)=n=\operatorname{desc}(A)$.

Next, suppose that $\operatorname{desc}(A)=\infty$.
If $\operatorname{desc}(A^*)=m<\infty$, then,
since $A^*$ is compact, applying the preceding
argument to $A^*$ shows that
$\operatorname{ker}((A^*)^m)$ has finite codimension.
Thus
$\operatorname{rank}((A^*)^m)
=\dim(\mathcal X^*/\operatorname{ker}((A^*)^m))<\infty$.
Then $\operatorname{rank}(A^m)<\infty$, which implies that
$\operatorname{desc}(A)<\infty$, a contradiction.
Therefore $\operatorname{desc}(A^*)=\infty$.
	\end{proof}

	\section{ Characterizing operators via ascent/descent of Lie products}
	
	In this section, we   characterize  some classes of bounded linear operators in terms of the ascent (descent) of Lie product.
	
	Recall that an operator $T \in \mathcal B(\mathcal X)$ is said to be algebraic if there exists a non-zero  polynomial $p(t)$ such that $p(T) = 0$; is said to be locally algebraic if  for each $x \in  \mathcal{X} $, there exists a polynomial $p_x(t)$ such that $p_x(T)x = 0 $; is said to be algebraic  of degree $n$ if  there exists a nonzero polynomial  $p(t)$  with degree  $n$  such that  $p(T) = 0$, and there is no nonzero polynomial of degree less than  $n$  annihilating  $T$.   Obviously,   any  algebraic operator is necessarily a locally algebraic operator, and the converse is true by Kaplansky Theorem. All finite rank operators are algebraic. For more details, refer \cite{HR1973}.	
	
	The following result gives a sufficient condition for an operator to be algebraic via the ascent  and the descent of its Lie product with finite rank operators.

\begin{prop}\label{al O}
	Assume that $A\in\mathcal B(\mathcal X)$ and $n>1$ is a fixed integer. If $\operatorname{asc}([A,T])<n$  holds for all $T\in\mathcal F_{n-1}(\mathcal X)$, then $A$ is an algebraic operator of degree at most $n$.
\end{prop}

\begin{proof}
	Assume, on the contrary, 	 that $A$ is not an algebraic operator  of degree $\leq n$. Then, there exists some $x_0 \in {\mathcal X}$ such that  $x_0, Ax_0, \dots, {A^n}x_0$ are linearly independent. Take $ \{f_0, f_1,\ldots, f_n \} \subset\mathcal X^*$ such that $\langle A^i x_0, f_j \rangle = \delta_{ij}$, $i, j = 0, 1, \ldots, n $.  Let $ \mathcal {Y}= \operatorname{span}\{x_0, Ax_0,  \ldots, A^nx_0 \} $ and $\mathcal Z = \bigcap\limits_{i = 0}^{n} \ker(f_i) $; then $\mathcal X=\mathcal Y \oplus \mathcal Z$. According to this space decomposition, $A$ can be represented as
	$$A= \begin{pmatrix}
		0 & 0 & \cdots  & 0& 0 & 0& a_{1} & A_{1} \\
		1 & 0 & \cdots  & 0 & 0 & 0&  a_{2} & A_{2} \\
		\vdots & \vdots & \ddots & \vdots &\vdots  & \vdots & \vdots & \vdots \\
		0 & 0 & \cdots  & 1 & 0 & 0&  a_{n-1} & A_{n-1}\\
		0 & 0 & \cdots  & 0 & 1 & 0&  a_{n} & A_{n}\\
		0 & 0 & \cdots  & 0 & 0 & 1&  a_{n+1} & A_{n+1} \\
		0 & 0 & \cdots  & 0 & 0 & 0&  B & A_{n+2}
	\end{pmatrix}.$$
	Taking rank $n-1$ operator $T = \operatorname{diag}(1, 2,\ldots,n-1,0,0 ) \oplus 0\in\mathcal B(\mathcal X)$,  a direct computation gives
	$$[A,T]= \begin{pmatrix}
		0 & 0 & \cdots  & 0 & 0 & 0 & -a_{1} & -A_{1} \\
		-1 & 0 & \cdots  & 0 & 0 & 0 & -2a_{2} & -2A_{2} \\
		\vdots & \vdots & \ddots & \vdots &\vdots  & \vdots & \vdots & \vdots \\
		0 & 0 & \cdots  & -1 & 0 & 0 & -(n-1)a_{n-1} & -(n-1)A_{n-1}\\
		0 & 0 & \cdots  & 0 &  n-1& 0 & 0 & 0\\
		0 & 0 & \cdots  & 0 & 0 & 0 & 0 & 0 \\
		0 & 0 & \cdots  & 0 & 0 & 0 & 0 & 0
	\end{pmatrix}$$ By  Proposition \ref{p1}(5) and Proposition \ref{op ma}, it is easy to see that $\operatorname {asc}([A,T]) =\operatorname {desc}([A,T])\geq n$, a contradiction.
	
	Hence	$A$ is  an algebraic operator of degree $\leq n$.
\end{proof}

		The following proposition gives an equivalent characterization of scalar operators by the ascent  of Lie products.

	\begin{prop}\label{FI}
		Assume that  $A \in \mathcal B(\mathcal X) $. Then the following statements are equivalent.
		
		{\rm (1)} $A \in \mathbb FI$.
		
		{\rm (2)} $\operatorname{asc}([A,T])=1$ for all  $T \in \mathcal B(\mathcal X)$.

		{\rm (3)} $\operatorname{asc}([A,N])=1$ for all  $N \in \mathcal N_1(\mathcal X)$.

	\end{prop}
	
	\begin{proof}
		
		The implications (1) $\Rightarrow$ (2) $\Rightarrow$ (3)  are obvious.  Thus, we only need  to prove  $(3) \Rightarrow (1)$.

		(3) $\Rightarrow$ (1): Assume, on the contrary, that (3) holds but $A\notin\mathbb FI$.
		Then there exists a nonzero $x_0\in\mathcal X$ such that $x_0$ and $Ax_0$ are linearly independent.
		Choose a non‑zero functional $f_0\in\mathcal X^*$ such that $f_0(x_0)=f_0(Ax_0)=0$. Set $N=x_0\otimes f_0$. Clearly, $N\in\mathcal N_1(\mathcal X)$.  However, by  Proposition~\ref{RP1} (1$'$), we have $\operatorname{asc}([A,N])\neq 1$, a contradiction.  Hence $A\in\mathbb FI$.
	\end{proof}

The following result characterizes scalar perturbations of finite-rank operators in terms of the ascent of their commutators.

\begin{prop}
	Assume $\mathcal X$ be an infinite-dimensional Banach
	space  and  $A\in B(\mathcal X)$.
	Then the following statements are equivalent:
	
		{\rm (1)} $A\in \mathcal F(\mathcal X)+\mathbb FI$.
		
		{\rm (2)} $\sup\limits_{T\in B(\mathcal X)}
		\operatorname{asc}([A,T])<\infty$.

		{\rm (3)} $\sup\limits_{\substack{T\in\mathcal F(\mathcal X)\\T^2=0}}\operatorname{asc}([A,T])<\infty$.
		\end{prop}

\begin{proof}
	$(1)\Rightarrow(2)$.
	Suppose that $A=\lambda I+F$, where
$\lambda \in\mathbb F$ and $\operatorname{rank}(F)=s<\infty$.
	For every $T\in B(\mathcal X)$, we have
	$\operatorname{rank}([A,T])
	=\operatorname{rank}([F,T])\leq 2s$.
	By   Proposition \ref{p1}(7) and Proposition \ref{rankn}, one gets $\operatorname{asc}([A,T])\leq 2s+1$,
	which proves (2). 

	$(2)\Rightarrow(3)$. This  is immediate.

	$(3)\Rightarrow(1)$.
	Suppose, to the contrary, that
	$A\notin \mathcal F(\mathcal X)+\mathbb FI$.
	
	Let $\mathcal W$ be arbitrary finite-dimensional
	subspace of $\mathcal X$. We first prove that
	there exists $x\in\mathcal X$ such that
	$x+\mathcal W$ and $Ax+\mathcal W$ are linearly
	independent in $\mathcal X/\mathcal W$.
	
	Otherwise, $I$ and $A$ are locally
	linearly dependent modulo $\mathcal W$.
	By \cite[pp.~452]{RM2002}, there  exist
	$\alpha,\beta\in\mathbb F$, not both zero, such that
	$\operatorname{rank}(\alpha I+\beta A)
	\leq\dim\mathcal W+1$.
	Since $\mathcal X$ is infinite-dimensional,
	$\beta\neq0$. It follows that
	\[
	A=\frac{1}{\beta}(\alpha I+\beta A)-\frac{\alpha}{\beta}I
	\in\mathcal F(\mathcal X)+\mathbb FI,
	\]
	a contradiction.
	
	Now fix any positive integer $r$, and 
take $x_1,\ldots,x_{r+1}\in\mathcal X$ such
	that $x_1,Ax_1,\ldots,x_{r+1},Ax_{r+1}$ are
	linearly independent. By the Hahn--Banach theorem,
	there exist $f_1,\ldots,f_r\in\mathcal X^*$ satisfying
	$f_i(x_j)=0$ and $f_i(Ax_j)=\delta_{ij}$ for
	$1\leq i\leq r$ and $1\leq j\leq r+1$.
	Set $T=-\sum_{i=1}^{r}x_{i+1}\otimes f_i$.  Obviously, $\operatorname{rank}(T)=r$ and $T^2=0$.
	It is easy to check that $Tx_j=0$ for $1\leq j\leq r+1$,
	$TAx_j=-x_{j+1}$ for $1\leq j\leq r$, and
	$TAx_{r+1}=0$. So one gets
	$[A,T]x_j=x_{j+1}$ for $1\leq j\leq r$ and $[A,T]x_{r+1}=0$.
	Consequently, we obtain
	\[
	[A,T]^rx_1=x_{r+1}\neq0 \text{ and }
	[A,T]^{r+1}x_1=0.
	\]
	It follows that
	$\operatorname{asc}([A,T])\geq r+1$.
	Since $r$ is arbitrary, one has
	$\sup\limits_{\substack{T\in\mathcal F(\mathcal X)\\
			T^2=0}}
	\operatorname{asc}([A,T])=\infty$,
	contrary to (3). Therefore,
	$A\in\mathcal F(\mathcal X)+\mathbb FI$.
	
	This completes the proof.
\end{proof}

	For the scalar permutation of rank-one operators, we have the following equivalent characterization.

	\begin{prop}\label{Rank1}
		Assume that $A\in\mathcal{B}(\mathcal{X})$ and $A\not\in \mathbb F I$. The following statements are equivalent.
		
		{\rm (1)} $A \in \mathcal{F}_1(\mathcal{X}) + \mathbb{F}I$.
		
		{\rm (2)} $\operatorname{asc}([A,T]) \in \{1,2,3\}$ for every $T \in \mathcal{B}(\mathcal{X})$.
		
		{\rm (3)} $\operatorname{asc}([A,T]) \in \{1,2,3\}$ for every $T \in \mathcal{F}_3(\mathcal{X})$.
	\end{prop}
	
	\begin{proof}
		The implications $(1)\Rightarrow(2)$ follow from Proposition \ref{RP1} and $(2)\Rightarrow(3)$ is obvious. Thus, it suffices to prove $(3)\Rightarrow(1)$.
		
		Suppose, on the contrary, that (3) holds but
		$A\notin\mathcal F_1(\mathcal X)+\mathbb F I$. Then
		$\operatorname{rank}(A-\omega I)\geq2$ for all $\omega\in\mathbb F$.
		By Propositions~\ref{al O}--\ref{FI} and the assumption
		$A\notin\mathbb F I$, one gets that $A$ is algebraic of degree
		$n\in\{2,3,4\}$.
		
		To obtain a contradiction with (3), it suffices to find $T\in\mathcal F_3(\mathcal X)$ such that either $[A,T]$ is invertible or there exists $x\in\mathcal X$
		such that $[A,T]^3x\neq0$ and $[A,T]^4x=0$.
		
		{\bf Case 1.} $\dim\mathcal X=3$.
		
		In this case, we prove that $A$ is algebraic of degree $3$. Indeed, if $A$ is algebraic
		of degree $2$, then one of the following hold:
		\[
		(A-\lambda I)^2=0,\ \ {\rm }\ \
		(A-\lambda I)(A-\mu I)=0\ \ {\rm and }\ \
		(A-aI)^2+b^2I=0,
		\]
		where \(\lambda,\mu\in\mathbb F\) with \(\lambda\neq\mu\) and \(a,b\in\mathbb R\) with \(b\neq0\). In the first two cases,
		$\operatorname{rank}(A-\omega_0 I)\leq1$ for some
		$\omega_0\in\mathbb F$, a contradiction. The third case
		is impossible since $\dim\mathcal X=3$. Thus $A$ is
		algebraic of degree $3$.
		
		Consequently, there exists $x\in\mathcal X$ such that
		$x,Ax,A^2x$ are linearly independent. Write
		$A^3x=a_0x+a_1Ax+a_2A^2x$, and define $T$ by
		$Tx=0$, $T(Ax)=x$, and $T(A^2x)=2Ax$. Then
		$\operatorname{rank}(T)=2$, and a direct computation gives
		$$[A,T]x=-x, \ \ {\rm }\ \ [A,T](Ax)=-Ax \ \ {\rm and}\ \
		[A,T](A^2x)=-a_1x-2a_2Ax+2A^2x.$$ Hence $[A,T]$ is invertible,
		a contradiction.
		
		{\bf Case 2.} $\dim\mathcal X\geq4$.
		
		We will construct the required $T$ by considering the algebraic degree of $A$.
		
		{\bf Case 2.1.} $A$ is algebraic of degree $2$.
		
		{\bf Subcase 2.1.1.} $p(t)=(t-\lambda)^2$.
		
		Write $A=\lambda I+N$. Then $N^2=0$ and $\operatorname{rank}(N)\geq2$.
		Take $y_1,y_2\in\mathcal X$ such that
		$x_1=Ny_1$ and $x_2=Ny_2$ are linearly independent.
		Then $x_1,x_2,y_1,y_2$ are linearly independent.
		Put $\mathcal M=\operatorname{span}\{x_1,x_2,y_1,y_2\}$
		and choose a closed complement $\mathcal L$ of
		$\mathcal M$ in $\mathcal X$. Define $T\in\mathcal B(\mathcal X)$ by
		$Tx_1=0$, $Tx_2=-y_1$, $Ty_1=y_2$, $Ty_2=0$
		and $T|_{\mathcal L}=0$.
		Then $\operatorname{rank}(T)=2$,
		$[A,T]y_2=y_1$, $[A,T]y_1=x_2$, $[A,T]x_2=-x_1$ and $[A,T]x_1=0$.
		Consequently,
		\[
		[A,T]^3y_2=-x_1\neq0\ \ {\rm and}\ \
		[A,T]^4y_2=0.
		\]
		
		{\bf Subcase 2.1.2.} $p(t)=(t-\lambda)(t-\mu)$ with $\lambda\neq\mu$.
		
		In this case,
		$\mathcal X=\ker(A-\lambda I)\oplus\ker(A-\mu I)$.
		Moreover,
		$\operatorname{rank}(A-\lambda I)=\dim\ker(A-\mu I)\geq2$
		and
		$\operatorname{rank}(A-\mu I)=\dim\ker(A-\lambda I)\geq2$.
		Choose linearly independent
		$x_1,x_2\in\ker(A-\lambda I)$ and
		$y_1,y_2\in\ker(A-\mu I)$. Put
		$\mathcal M=\operatorname{span}\{x_1,x_2,y_1,y_2\}$
		and choose a closed complement $\mathcal L$ of
		$\mathcal M$ in $\mathcal X$. Set $c=\mu-\lambda$. Define $T\in\mathcal B(\mathcal X)$ by
		$Tx_1=0$, $Tx_2=\frac{1}{c}y_1$,
		$Ty_1=-\frac{1}{c}x_1$, $Ty_2=-\frac{1}{c}x_2$
		and $T|_{\mathcal L}=0$.
		Then $\operatorname{rank}(T)=3$, and
		$[A,T]y_2=x_2$, $[A,T]x_2=y_1$, $[A,T]y_1=x_1$ and $[A,T]x_1=0$.
		Thus
		\[
		[A,T]^3y_2=x_1\neq0
		\ \ {\rm and}\ \
		[A,T]^4y_2=0.
		\]
		
		{\bf Subcase 2.1.3.} $\mathbb F=\mathbb R$ and $p(t)=t^2-2at+(a^2+b^2)$
		for some $a,b\in\mathbb R$ with $b\neq0$.
		
		Write $A=aI+bJ$, where $J^2=-I$. Since
		$\dim\mathcal X$ is even, we consider two possibilities.
		
		If $\dim\mathcal X\in\{4,6\}$, take a basis
		$\{x_j,Jx_j:1\leq j\leq n\}$, where
		$n=\frac{\dim\mathcal X}{2}\leq3$. Put
		$\mathcal M=\operatorname{span}\{x_j,Jx_j:1\leq j\leq n\}$
		and take a closed complement $\mathcal L$ of
		$\mathcal M$ in $\mathcal X$. Define $T\in\mathcal B(\mathcal X)$ by
		$Tx_j=x_j$ and $T(Jx_j)=0$ for every $j$
		and $T|_{\mathcal L}=0$.
		Then $\operatorname{rank}(T)=n\leq3$,
		$[A,T]x_j=bJx_j$ and $[A,T](Jx_j)=bx_j$. Hence $[A,T]$ is invertible.
		
		If $\dim\mathcal X\geq8$, take
		$x_1,x_2,x_3,x_4\in\mathcal X$ such that
		$\{x_j,Jx_j:1\leq j\leq4\}$ is linearly independent.
		Put $\mathcal M=\operatorname{span}\{x_j,Jx_j:1\leq j\leq4\}$
		and choose a closed complement $\mathcal L$ of
		$\mathcal M$ in $\mathcal X$. Define $T\in\mathcal B(\mathcal X)$ by
		$Tx_1=0$, $Tx_j=x_{j-1}$ for $j=2,3,4$,
		$T(Jx_j)=0$ for $j=1,2,3,4$,
		and $T|_{\mathcal L}=0$.
		Then $\operatorname{rank}(T)=3$,
		\[
		[A,T]^3x_4=b^3Jx_1\neq0
		\ \ {\rm and}\ \
		[A,T]^4x_4=0.
		\]
		
			{\bf Case 2.2.} $A$ is algebraic of degree $3$.
		
		Choose $x\in\mathcal X$ such that
		$x,Ax,A^2x$ are linearly independent, and put
		$\mathcal M=\operatorname{span}\{x,Ax,A^2x\}$.
		Then $\mathcal M$ is $A$-invariant. Write
		$A^3x=a_0x+a_1Ax+a_2A^2x$ and take
		$y\in\mathcal X\setminus\mathcal M$.
		
		Define $T$ on $\mathcal M$ by
		$Tx=T(Ax)=0$ and $T(A^2x)=x$.
		We consider two cases.
		
		If $Ay\in\mathcal M+\mathbb Fy$, write
		$Ay=u+\mu y$, where $u\in\mathcal M$ and
		$\mu\in\mathbb F$, and set $Ty=Ax$.
		Otherwise, set $Ty=0$ and $T(Ay)=-A^2x$.
		In either case, extend $T$ by zero on a closed
		complement of the subspace on which it has been
		defined. Clearly, $T\in\mathcal F_2(\mathcal X)$.
		
		A direct computation gives
		$[A,T]x=0$, $[A,T](Ax)=-x$ and
		$[A,T](A^2x)=Ax-a_2x$. Moreover, in the first
		case, $[A,T]y=A^2x-\mu Ax-Tu$, while in the
		second case, $[A,T]y=A^2x$. Thus, in either case,
		$[A,T]y\in A^2x+\operatorname{span}\{x,Ax\}$.
		Consequently, $[A,T]^2y\in Ax+\mathbb Fx$,
		and hence $$[A,T]^3y=-x\neq0 \ \ {\rm and}\ \
		[A,T]^4y=0.$$

		{\bf Case 2.3.} $A$ is algebraic of degree $4$.
		
		There exists $x\in\mathcal X$ such that
		$x,Ax,A^2x,A^3x$ are linearly independent.
		Write $A^4x=a_0x+a_1Ax+a_2A^2x+a_3A^3x$.
		Put $\mathcal M=\operatorname{span}\{x,Ax,A^2x,A^3x\}$
		and take a closed complement $\mathcal L$ of
		$\mathcal M$ in $\mathcal X$. Define $T\in\mathcal B(\mathcal X)$ by
		$Tx=0$, $T(Ax)=0$, $T(A^2x)=-x$, $T(A^3x)=-2Ax$
		and $T|_{\mathcal L}=0$.
		Then $\operatorname{rank}(T)=2$,
		$[A,T]x=0$, $[A,T](Ax)=x$, $[A,T](A^2x)=Ax$ and
		$[A,T](A^3x)=-2A^2x+a_2x+2a_3Ax$.
		Consequently, one gets
		\[
		[A,T]^3(A^3x)=-2x\neq0
		\ \ {\rm and}\ \
		[A,T]^4(A^3x)=0.
		\]
		
		Combining the above all cases,
		we get a contradiction under the assumption $\operatorname{rank}(A-\omega I)\geq 2$ for all $\omega \in \mathbb{F}$. Therefore, $A \in \mathcal{F}_1(\mathcal{X}) + \mathbb{F}I$, finishing the proof of $(3)\Rightarrow(1)$.
	\end{proof}

 	We now give a characterization of
	$\mathcal N_1(\mathcal X)+\mathbb FI$ within
	$\mathcal F_1(\mathcal X)+\mathbb FI$ in terms of
	the ascent of Lie products.

	\begin{prop}\label{Rank1N}
		Assume that  $A \in \mathcal F_1(\mathcal X)+\mathbb{F}I$. The following  statements are equivalent.
		
		{\rm (1)} $A \in \mathcal N_1(\mathcal X)+\mathbb{F}I$;
		
		{\rm (2)} $\operatorname{asc}([A,T]) \in \{1,2\}$ for every $T \in \mathcal F_1(\mathcal X)+\mathbb{F}I$;
		
		{\rm (3)} $\operatorname{asc}([A,T]) \in \{1,2\}$ for every $T \in \mathcal F_1(\mathcal X)$.
	\end{prop}
	
	\begin{proof}
		(1) $\Rightarrow$ (2): The conclusion holds trivially by Proposition \ref{two1}.
		
		(2) $\Rightarrow$ (3): This implication is straightforward.
		
		(3) $\Rightarrow$ (1):  Write $A=x\otimes f+\xi I$ for some scalar $\xi\in\mathbb{F}$ with $f(x)=c$. Suppose that $c\not=0$.
		Take two nonzero vectors $y,z \in \mathcal X$ and a linear functional $g \in \mathcal X^*$ such that $\{x,y,z\}$ is  a linearly independent set  and satisfies
		$$f(y)=c,\quad f(z)\not\in\{c, 1\},\quad g(x)=g(y)=g(z)=1.$$
		It is clear that $f$ and $g$ are linearly independent.	Let $T=y \otimes g$, and then
		$[A,T]=c x\otimes g-y\otimes f$
		and
		\[
		\begin{aligned}
			[A,T]^2 &= \big(c x\otimes g-y\otimes f\big)^2 \\
			&= c^2 x\otimes g-c x\otimes f-c^2 y\otimes g+c y\otimes f = c(x-y)\otimes(c g-f).
		\end{aligned}
		\]
		Hence,  $\operatorname{rank}([A,T])=2$ and $\operatorname{rank}([A,T]^2)=1$. Combining this with Proposition \ref{RP1}, we deduce that $\operatorname{asc}([A,T])=3$, a contradiction with (3). Hence $c=0$ and  $A \in \mathcal N_1(\mathcal X)+\mathbb{F}I$.
	\end{proof}
	
	We next consider the sum of two operators in
	$\mathcal N_1(\mathcal X)+\mathbb FI$ and
	the following proposition gives a characterization
	of when their sum also belongs to
	$\mathcal N_1(\mathcal X)+\mathbb FI$.

\begin{prop}\label{sim-scalar}
	Assume that $A_1,A_2\in
	\mathcal N_1(\mathcal X)+\mathbb FI$ satisfy
	$A_1\notin\operatorname{span}\{A_2,I\}$.
	Then the following statements are equivalent.
	
	{\rm (1)}
	$A_1+A_2\in\mathcal N_1(\mathcal X)+\mathbb FI$.

{\rm (2)}
There exist $B_1,B_2\in\mathcal N_1(\mathcal X)$
such that $B_j\notin\operatorname{span}\{A_i,I\}$
for all $i,j\in\{1,2\}$ and for every
$T\in\mathcal B(\mathcal X)$,
$\operatorname{asc}([T,A_i])\in\{2,3\}$
for $i=1,2$ implies
$\operatorname{asc}([T,B_1])\in\{2,3\}$ or $\operatorname{asc}([T,B_2])\in\{2,3\}$.
	
	{\rm (3)}
	There exist $B_1,B_2\in\mathcal N_1(\mathcal X)+\mathbb FI$
	such that $B_j\notin\operatorname{span}\{A_i,I\}$
	for all $i,j\in\{1,2\}$ and for every
	$T\in\mathcal F_3(\mathcal X)$,
	$\operatorname{asc}([T,A_i])\in\{2,3\}$
	for $i=1,2$ implies
$\operatorname{asc}([T,B_1])\in\{2,3\}$ or $\operatorname{asc}([T,B_2])\in\{2,3\}$.
\end{prop}

\begin{proof}

			Write
		\(A_1=x\otimes f+\alpha_1I\),
		\(A_2=y\otimes g+\alpha_2I
		\in\mathcal N_1(\mathcal X)+\mathbb FI\),
		where \(\alpha_1,\alpha_2\in\mathbb F\),
		\(0\neq x,y\in\mathcal X\), and
		\(0\neq f,g\in\mathcal X^*\).
		Since \(A_1\notin\operatorname{span}\{A_2,I\}\),
		at least one of the sets \(\{x,y\}\) and \(\{f,g\}\)
		is linearly independent.

	$(1)\Rightarrow(2)$.
	Suppose that
	$A_1+A_2\in\mathcal N_1(\mathcal X)+\mathbb FI$.
	Then there exist $R\in\mathcal N_1(\mathcal X)$
	and $\gamma\in\mathbb F$ such that
	$A_1+A_2=R+\gamma I$, or equivalently,
	\[
	x\otimes f+y\otimes g-R
	=(\gamma-\alpha_1-\alpha_2)I.
	\]
	If $\dim\mathcal X\geq4$, then
	$\operatorname{rank}(x\otimes f+y\otimes g-R)
	\leq3<\dim\mathcal X$,
	which implies $\gamma-\alpha_1-\alpha_2=0$.
	If $\dim\mathcal X=3$,  then one gets
	\[
	0=\operatorname{Tr}(x\otimes f+y\otimes g-R)
	=3(\gamma-\alpha_1-\alpha_2).
	\]
	Thus, in either case,
	$x\otimes f+y\otimes g=R$, which implies either $\{x,y\}$ or $\{f,g\}$ is linearly
	dependent.
	We consider two cases.
	
	First, suppose that $x,y$ are linearly dependent.
	Then, we may without loss of generality write $A_1=x\otimes f+\alpha_1I$ and $A_2=x\otimes g+\alpha_2I$.
	Set $$B_1=x\otimes(f+g) \text{ and } B_2=x\otimes(f+2g).$$
	Clearly, $B_1,B_2\in\mathcal N_1(\mathcal X)$ and $B_j\notin\operatorname{span}\{A_i,I\}$ for $i,j\in\{1,2\}$.
	Let $T\in\mathcal B(\mathcal X)$ satisfy $\operatorname{asc}([T,A_i])\in\{2,3\}$ for $i=1,2$.
By Proposition~\ref{RP1}, one has
	$f(Tx)=g(Tx)=0$, $[T,A_1]\neq0$ and $ [T,A_2]\neq0$.
	Then $(f+g)(Tx)=(f+2g)(Tx)=0$. 	Moreover, \([T,B_1]\) and \([T,B_2]\) cannot both be zero;
	otherwise \([T,A_2]=[T,B_2]-[T,B_1]=0\),
	a contradiction.
	Hence, it follows from Proposition~\ref{RP1} that
	$\operatorname{asc}([T,B_1])\in\{2,3\}$ if $[T,B_1] \not=0$
and $\operatorname{asc}([T,B_2])\in\{2,3\}$ if $[T,B_2] \not=0$
	
	Next, suppose that $f,g$ are linearly dependent.
	Then we may write
	$A_1=x\otimes f+\alpha_1I$ and $ A_2=y\otimes f+\alpha_2I$.
	Set $B_1=(x+y)\otimes f$ and $B_2=(x+2y)\otimes f$.
		A similar argument yields the required conclusion.

	$(2)\Rightarrow(3)$.
	This is immediate, since
	$\mathcal N_1(\mathcal X)\subseteq
	\mathcal N_1(\mathcal X)+\mathbb FI$
	and $\mathcal F_3(\mathcal X)\subseteq\mathcal B(\mathcal X)$.

$(3)\Rightarrow(1)$.
Suppose, on the contrary, that \(A_1+A_2\notin\mathcal N_1(\mathcal X)+\mathbb FI\). Then both \(\{x,y\}\) and \(\{f,g\}\) are linearly independent. Otherwise, \(x\otimes f+y\otimes g\) has rank at most one and hence belongs to \(\mathcal N_1(\mathcal X)\), contradicting the assumption.

Write \(B_j=z_j\otimes h_j+\gamma_jI
\in\mathcal N_1(\mathcal X)+\mathbb FI\),
where \(h_j(z_j)=0\), \(j=1,2\).
Since \(B_j\notin\operatorname{span}\{A_i,I\}\),
we have \(z_j\otimes h_j\notin
\operatorname{span}\{x\otimes f\}\) and
\(z_j\otimes h_j\notin
\operatorname{span}\{y\otimes g\}\) for \(j=1,2\).

We shall construct
\(T\in\mathcal F_3(\mathcal X)\) such that
\(\operatorname{asc}([T,A_i])\in\{2,3\}\) for \(i=1,2\),
but \(\operatorname{asc}([T,B_1])=\operatorname{asc}([T,B_2])=1\).
By Proposition~\ref{RP1}, it suffices to take \(T\in\mathcal F_3(\mathcal X)\)
satisfying \(f(Tx)=g(Ty)=0\),
\([T,A_i]\neq0\) for \(i=1,2\) but
\(h_j(Tz_j)\neq0\) for \(j=1,2\).
This will contradict (3).

We first show that, for each \(i\in\{1,2\}\),
there exists a rank-one operator
\(R_i=u_i\otimes\varphi_i\) such that
\(f(R_ix)=g(R_iy)=0\) and \(h_i(R_iz_i)\neq0\).
We first consider \(B_1=z_1\otimes h_1+\gamma_1 I\).

{\bf Case 1.}
\(z_1\notin\operatorname{span}\{x,y\}\).

Then \(x,y,z_1\) are linearly independent.
Take \(\varphi\in\mathcal X^*\) such that
\(\varphi(x)=\varphi(y)=0\) and
\(\varphi(z_1)\neq0\).
Since \(h_1\neq0\), take \(u\in\mathcal X\)
such that \(h_1(u)\neq0\).
Taking \(R_1=u\otimes\varphi\), one gets
\(f(R_1x)=g(R_1y)=0\) and \(h_1(R_1z_1)\neq0\).

\textbf{Case 2.}
$z_1\in\operatorname{span}\{x,y\}$ but
$h_1\notin\operatorname{span}\{f,g\}$.

Since $f,g,h_1$ are linearly independent,
we may take $u\in\mathcal X$ such that
$f(u)=g(u)=0$ and $h_1(u)=1$.
Choose $\varphi\in\mathcal X^*$ such that
$\varphi(z_1)=1$ and set $R_1=u\otimes\varphi$.
Then $f(R_1x)=g(R_1y)=0$, while
$h_1(R_1z_1)=1\neq0$.

\textbf{Case 3.}
\(z_1\in\operatorname{span}\{x,y\}\) and
\(h_1\in\operatorname{span}\{f,g\}\).

Write \(z_1=ax+by\) and \(h_1=cf+dg\).
Since \(z_1\otimes h_1\notin
\operatorname{span}\{x\otimes f\}\) and
\(z_1\otimes h_1\notin
\operatorname{span}\{y\otimes g\}\),
we must have \(bc\neq0\) or \(ad\neq0\).

If \(bc\neq0\), take
\(u\in\ker g\) with \(f(u)\neq0\) and
\(\varphi\in\mathcal X^*\) such that
\(\varphi(x)=0\) and \(\varphi(y)\neq0\).
Then \(R_1=u\otimes\varphi\) satisfies
\(f(R_1x)=g(R_1y)=0\) and
\(h_1(R_1z_1)=bcf(u)\varphi(y)\neq0\).

Otherwise, \(ad\neq0\).
Choose \(u\in\ker f\) with \(g(u)\neq0\)
and \(\varphi\in\mathcal X^*\) such that
\(\varphi(y)=0\), \(\varphi(x)\neq0\).
Then \(R_1=u\otimes\varphi\) satisfies
\(f(R_1x)=g(R_1y)=0\) and
\(h_1(R_1z_1)=adg(u)\varphi(x)\neq0\).

Thus, in all cases, we obtain a rank-one operator
\(R_1\) satisfying \(f(R_1x)=g(R_1y)=0\) and
\(h_1(R_1z_1)\neq0\). Similarly, we can obtain
a rank-one operator \(R_2\) satisfying
\(f(R_2x)=g(R_2y)=0\) and
\(h_2(R_2z_2)\neq0\).
Since \(h_1(R_1z_1)\neq0\) and \(h_2(R_2z_2)\neq0\),
each equation \(h_j((R_1+tR_2)z_j)=0\), \(j=1,2\),
has at most one solution. Hence, we can choose
\(t_0\in\{1,2,3\}\) such that
\(h_j((R_1+t_0R_2)z_j)\neq0\) for \(j=1,2\). Let \(R=R_1+t_0R_2\).
Then \(\operatorname{rank}R\leq2\),
\(f(Rx)=g(Ry)=0\) and
\(h_j(Rz_j)\neq0\) for \(j=1,2\).

Next, since \(\dim\mathcal X\geq3\) and \(f,g\)
are linearly independent, choose
\(0\neq u_0\in\ker f\cap\ker g\).
Also, 	take \(\varphi_0\in\mathcal X^*\)
such that \(\varphi_0(x)\varphi_0(y)\neq0\)
and set \(T_0=u_0\otimes\varphi_0\).
Then \(f(T_0x)=g(T_0y)=0\), while
\([T_0,A_1]=\varphi_0(x)u_0\otimes f\neq0\)
and \([T_0,A_2]=\varphi_0(y)u_0\otimes g\neq0\).

Finally, since \(h_j(Rz_j)\neq0\) and
\([T_0,A_i]\neq0\), each of the equations
\[
h_j((T_0+\lambda R)z_j)=0 \text{ and }
[T_0+\lambda R,A_i]=0,
\]
\(i,j=1,2\),
has at most one solution in \(\lambda\).
Since \(\mathbb F\) is infinite, we can take
\(\lambda_0\in\mathbb F\) such that
\(h_j((T_0+\lambda_0R)z_j)\neq0\) for \(j=1,2\)
and \([T_0+\lambda_0R,A_i]\neq0\) for \(i=1,2\).
Set \(T=T_0+\lambda_0 R\).
Then \(\operatorname{rank}T\leq
\operatorname{rank}T_0+\operatorname{rank}R\leq3\).
Moreover, \(f(Tx)=g(Ty)=0\),
\([T,A_i]\neq0\) for \(i=1,2\) but
\(h_j(Tz_j)\neq0\) for \(j=1,2\).
This contradicts (3).

Therefore,
\(A_1+A_2\in\mathcal N_1(\mathcal X)+\mathbb FI\),
and the proof is complete.
\end{proof}

 The following result gives a characterization of when an operator $B$ is a linear combination  of operator $A$ and the identity $I$
in terms of the ascent of
Lie products.

\begin{prop}\label{de}
	Assume that $A\in\mathcal B(\mathcal X)\setminus\mathbb FI$
	and $B\in\mathcal B(\mathcal X)$.
	Then the following statements are equivalent.
	
	{\rm (1)} $B=\lambda A+\beta I$ for some
	$\lambda\in\mathbb F^*$ and $\beta\in\mathbb F$.
	
	{\rm (2)} For every
	$N\in\mathcal N_1(\mathcal X)+\mathbb FI$,
	$\operatorname{asc}([A,N])\in\{2,3\}$
	implies $\operatorname{asc}([B,N])\in\{2,3\}$.
	
	{\rm (3)} For every
	$N\in\mathcal N_1(\mathcal X)$,
	$\operatorname{asc}([A,N])\in\{2,3\}$
	implies $\operatorname{asc}([B,N])\in\{2,3\}$.
\end{prop}

\begin{proof}
	The implication $(1)\Rightarrow(2)$ follows from
	$[B,N]=\lambda[A,N]$ and $\lambda\neq0$.
	Since $[A,N+\alpha I]=[A,N]$ and
	$[B,N+\alpha I]=[B,N]$ for every $\alpha\in\mathbb F$,
	conditions (2) and (3) are equivalent.
	It remains to prove $(3)\Rightarrow(1)$.
	
Assume (3) holds.  
	 We first prove that $B=\lambda A+\beta I$ for some
	 $\lambda,\beta\in\mathbb F$.
	 
	 Recall from \cite{XF2012} that, $B=\lambda A+\beta I$  if and only if $Bx=\lambda_x Ax+\beta_x x$ holds for all $x\in\mathcal X$. Suppose, to the contrary, then there exists
	$x_0\in\mathcal X$ such that
	$Bx_0\notin\operatorname{span}\{x_0,Ax_0\}$. 
	
	{\bf Case 1.} $x_0$ and $Ax_0$ are linearly independent.
	
	Then $x_0,Ax_0,Bx_0$ are linearly independent.
	Take $f_0\in\mathcal X^*$ such that
	$f_0(x_0)=f_0(Ax_0)=0$ and $f_0(Bx_0)\neq0$.
	Set $N=x_0\otimes f_0\in\mathcal N_1(\mathcal X)$.
	Since $[A,N]\neq0$, Proposition~\ref{RP1} gives
	$\operatorname{asc}([A,N])\in\{2,3\}$ and
	$\operatorname{asc}([B,N])=1$, contrary to (3).
	
	{\bf Case 2.} $Ax_0=\gamma x_0$ for some
	$\gamma\in\mathbb F$.
	
	Since $Bx_0\notin\mathbb Fx_0$, we may take
	$f_0\in\mathcal X^*$ such that
	$f_0(x_0)=0$ and $f_0(Bx_0)=1$.
	For any $h\in\mathcal X^*$ satisfying
	$h(x_0)=h(Bx_0)=0$, set $k=f_0+h$ and
	$N=x_0\otimes k$.
	Then $k(x_0)=0$ and $k(Bx_0)=1$, so
	$\operatorname{asc}([B,N])=1$.
	On the other hand,
	$[A,N]=x_0\otimes(\gamma k-A^*k)$
	and $(\gamma k-A^*k)(x_0)=0$.
	Thus $[A,N]^2=0$, and condition (3) implies
	$[A,N]=0$. Hence
	$A^*(f_0+h)=\gamma(f_0+h)$.
	Taking $h=0$, we obtain $A^*f_0=\gamma f_0$.
	It follows that $A^*h=\gamma h$ for every
	$h\in\mathcal X^*$ satisfying
	$h(x_0)=h(Bx_0)=0$.
	
	For any $g\in\mathcal X^*$ with $g(x_0)=0$,
	set $h=g-g(Bx_0)f_0$.
	Then $h(x_0)=h(Bx_0)=0$, and so
	$A^*g=g(Bx_0)A^*f_0+A^*h=\gamma g$.
	Thus, for every $y\in\mathcal X$,
	$g((A-\gamma I)y)=0$ whenever $g(x_0)=0$.
It follows that
	$\operatorname{ran}(A-\gamma I)\subseteq\mathbb Fx_0$.
	Consequently, one gets $A=\gamma I+x_0\otimes g_0$
	for some nonzero $g_0\in\mathcal X^*$
	satisfying $g_0(x_0)=0$.
	
	Since $\dim\mathcal X\geq3$, choose
	$y_0\in\mathcal X$ with $g_0(y_0)\neq0$
	and $z_0\in\ker g_0\setminus\mathbb Fx_0$.
	Set $y_1=y_0$ and $y_2=y_0+z_0$.
	Then $x_0,y_1,y_2$ are linearly independent
	with $g_0(y_1)=g_0(y_2)=g_0(y_0)\neq0$.
	For $j=1,2$, we have
	$Ay_j=\gamma y_j+g_0(y_0)x_0$ and
	$A(x_0+y_j)=\gamma(x_0+y_j)+g_0(y_0)x_0$.
	Hence, we obtain that
	$$\operatorname{span}\{y_j,Ay_j\}
	=\operatorname{span}\{x_0,y_j\}
	=\operatorname{span}\{x_0+y_j,A(x_0+y_j)\}.$$
	Since both $y_j,Ay_j$ and
	$x_0+y_j,A(x_0+y_j)$ are linearly independent,
	the Case 1 yields
	$By_j,B(x_0+y_j)\in\operatorname{span}\{x_0,y_j\}$.
	Therefore,
	$Bx_0=B(x_0+y_j)-By_j
	\in\operatorname{span}\{x_0,y_j\}$
	for $j=1,2$, and consequently
	$Bx_0\in\operatorname{span}\{x_0,y_0\}
	\cap\operatorname{span}\{x_0,y_0+z_0\}
	=\mathbb Fx_0$. This is a contradiction.

Thus we obtain that
$B=\lambda A+\beta I$ for some
$\lambda,\beta\in\mathbb F$.
It remains to show that $\lambda\neq0$.
Otherwise, $B=\beta I$ for some $\beta \in \mathbb F$.
Since $A\notin\mathbb FI$, we can take
$y_0\in\mathcal X$ such that $y_0$ and
$Ay_0$ are linearly independent and
a nonzero $f_0\in\mathcal X^*$ satisfying
$f_0(y_0)=f_0(Ay_0)=0$.
For $N=y_0\otimes f_0$,
Proposition~\ref{RP1} gives
$\operatorname{asc}([A,N])\in\{2,3\}$ but $\operatorname{asc}([B,N])=1$, a contradiction.
Therefore $\lambda\neq0$, and
$(3)\Rightarrow(1)$
is established.
\end{proof}

\begin{rem}
Propositions~\ref{rankn}--\ref{two1} are still hold if the ``ascent'' is replaced by ``descent''.
 Indeed, $\operatorname{asc}(S)=\operatorname{desc}(S)$ for every finite-rank operator $S$, and $[A,T]$ has finite rank whenever either $A$ or $T$ has finite rank. Consequently, the corresponding results for descent follow directly from those for ascent. For example, we obtain the following descent analogue of Proposition~\ref{FI}.
\end{rem}

	\begin{prop}
	Assume that  $A \in \mathcal B(\mathcal X) $. Then the following statements are equivalent.
	
	{\rm (1)} $A \in \mathbb FI$.
	
	{\rm (2)} $\operatorname{desc}([A,T])=1$ for all  $T \in \mathcal B(\mathcal X)$.

	{\rm (3)} $\operatorname{desc}([A,N])=1$ for all  $N \in \mathcal N_1(\mathcal X)$.

\end{prop}

	\section{Maps preserving  the ascent/descent  of Lie product of operators}
	
	In this section,  we give an application of some results in Sections 2-3 to characterize all  maps with range containing $\mathcal F_3(\mathcal X)$ that preserve the ascent (descent) of Lie product on $\mathcal B(\mathcal X)$.
	
	The following is  one of our main results in this section which reveals that the maps $\phi $ on  infinite-dimensional Banach space operators  preserving  the ascent  of Lie product have the form $\phi=f\psi+gI$, where $\psi$ is a ring isomorphism  and $f,g$ are (non-linear) functionals.
	
	\begin{thm}\label{1}
		Assume that $\mathcal X$ is a real or complex Banach space of dimension $\geq 3$ and $\phi : \mathcal B(\mathcal X) \rightarrow \mathcal B(\mathcal X)$ is  a  map with range containing $\mathcal F_3(\mathcal X)$.
		Then $\phi$ satisfies
		$$ \operatorname{asc}([A,B]) = \operatorname{asc}( [\phi(A), \phi(B)] )\quad {\rm for\ all}\ \ A, B \in {\mathcal B}(\mathcal{X})$$
		if and only if
		
		{\rm (1)} $\dim \mathcal X=\infty$, there exists an invertible bounded linear or conjugate-linear operator $T : \mathcal X \to \mathcal X$, a nonlinear functional  $f: \mathcal B(\mathcal X) \to \mathbb F^*$ and  a nonlinear functional $g: \mathcal B(\mathcal{X}) \to \mathbb{F}$  such that
		$$\phi(A) = f(A) TAT^{-1}+g(A)I\ \ {\rm for\ all} \ \ A \in \mathcal B(\mathcal X;$$	
		
		{\rm (2)}   $\dim \mathcal X=n<\infty$, identifying $\mathcal B(\mathcal X)$ as $\mathcal M_n(\mathbb F)$,   there exists  an invertible matrix $T\in \mathcal M_n(\mathbb F)$, an automorphism $ \tau:\mathbb{F}\rightarrow\mathbb F $, a nonlinear functional $f: \mathcal M_n(\mathbb F) \to \mathbb F^*$ and a nonlinear functional $g: \mathcal M_n(\mathbb{F}) \to \mathbb{F}$ such that either
		$$\phi(A)= f(A)TA_\tau T^{-1}+g(A)I\ \ {\rm for\ all}\ \  A\in \mathcal M_n(\mathbb F), $$
		or
		$$\phi(A)= f(A)TA_\tau^{\operatorname{tr}} T^{-1}+g(A)I\ \ {\rm for\ all}\ \   A \in \mathcal M_n(\mathbb F),$$
		where, for $A=[a_{ij}]$, $A_\tau=[\tau(a_{ij})]$ and $A^{\operatorname{tr}}$ denotes the transpose of $A$.
	\end{thm}

We first give the following useful lemma.

	\begin{lem}\label{lem2}
		Assume $\mathcal X$ is an infinite-dimensional Banach space.
		Then there exists a commutator $C\in\mathcal B(\mathcal X)$
		such that $\operatorname{asc}(C^*)\not=\operatorname{asc}(C)$.
	\end{lem}
	
	\begin{proof}
	As $\mathcal X$ is infinite-dimensional, we can choose a sequence $\{e_n\}_{n=1}^\infty$ of unit
		vectors in $\mathcal X$ and a sequence
		$\{f_n\}_{n=1}^\infty$ of bounded linear functionals in
		$\mathcal X^*$ such that
		$\langle e_n,f_m\rangle=f_m(e_n)=\delta_{mn}$.
		This can be done as follows. Take a unit vector
		$e_1\in\mathcal X$. Then $\mathcal X=[e_1]\oplus\mathcal M_1$.
		By the Hahn-Banach theorem, there exists a linear functional
		$f_1\in\mathcal X^*$ such that $\|f_1\|=1$,
		$\langle e_1,f_1\rangle=1$ and $\ker f_1=\mathcal M_1$.
		Assume $\{e_k\}_{k=1}^n$ and $\{f_k\}_{k=1}^n$ have been
		taken for $n$. Consider the space decomposition
		$\mathcal X={\rm span}\{e_k\}_{k=1}^n\oplus\mathcal M_n$.
		Taking a unit vector $e_{n+1}\in\mathcal M_n$, we have
		$\mathcal X={\rm span}\{e_k\}_{k=1}^{n+1}\oplus
		\mathcal M_{n+1}$ with $\mathcal M_{n+1}\subset\mathcal M_n$.
		By the Hahn-Banach theorem, there exists
		$f_{n+1}\in\mathcal X^*$ such that
		$f_{n+1}(e_k)=0$ for $k=1,\ldots,n$ and
		$f_{n+1}(e_{n+1})=1$.
		Inductively, we can obtain the desired sequences.
		
		Next, take $r_n=\max\{1,\|f_1\|,\ldots,\|f_n\|\}$ and let
		$\alpha_n=\beta_n=2^{-n}/r_n$.
		Then $\{\alpha_n\},\{\beta_n\}\in l_1$,
		$\alpha_n>\alpha_{n+1}>0$, $\beta_n>\beta_{n+1}>0$,
		and $\sum\limits_{n=1}^\infty\alpha_n\|f_n\|<\infty$,
		$\sum\limits_{n=1}^\infty\beta_n\|f_n\|<\infty$.
		Moreover, letting
		$\gamma_n=\alpha_n(\beta_n-\beta_{n+1})$,
		we have $\sum\limits_{n=1}^\infty\gamma_n\|f_n\|<\infty$.
		
		Now, let $$C=\sum\limits_{n=1}^\infty\gamma_n e_{n+1}\otimes f_n.$$
		Since $\|C\|\leq\sum\limits_{n=1}^\infty
		\gamma_n\|e_{n+1}\otimes f_n\|
		=\sum\limits_{n=1}^\infty\gamma_n\|f_n\|<\infty$, one gets $C\in\mathcal B(\mathcal X)$.
		Let $A=\sum\limits_{n=1}^\infty\alpha_n e_{n+1}\otimes f_n$
		and $B=\sum\limits_{n=1}^\infty\beta_n e_n\otimes f_n$.
		It follows  that
		$A,B\in\mathcal B(\mathcal X)$ and $C=AB-BA=[A,B]$.
		Obviously, $\ker (C)=\bigcap\limits_{n=1}^\infty\ker (f_n)$.
		As $C^2=\sum\limits_{n=1}^\infty
		\gamma_n\gamma_{n+1}e_{n+2}\otimes f_n$,
		we see that $\ker (C^2)=\bigcap\limits_{n=1}^\infty\ker (f_n)
		=\ker (C)$, which implies that
		$\operatorname{asc}(C)=0$ or $1$.
		Note that $C^*=\sum\limits_{n=1}^\infty
		\gamma_n f_n\otimes e_{n+1}$ and
		$(C^*)^2=\sum\limits_{n=1}^\infty
		\gamma_n\gamma_{n+1}f_n\otimes e_{n+2}$.
		It follows that
		$\ker (C^*)=\{e_2,e_3,\ldots,e_n,\ldots\}^\perp$,
		while $\ker((C^*)^2)
		=\{e_3,e_4,\ldots,e_n,\ldots\}^\perp$.
		More generally, for every positive integer $k$,
		$\ker((C^*)^k)=\{e_{k+1},e_{k+2},\ldots\}^\perp$.
		Consequently, $\ker((C^*)^k)\subsetneq\ker((C^*)^{k+1})$
		for every $k\geq1$, and hence
		$\operatorname{asc}(C^*)=\infty$.
		Therefore,
		$\operatorname{asc}(C^*)\not=\operatorname{asc}(C)$.
	\end{proof}

	\begin{proof}[Proof of Theorem \ref{1}]
		The ``if" part is obvious  by Proposition \ref{p1}(1)-(8).

	We will prove the ``only if" part by several claims.
	In the sequel, assume that $\phi : \mathcal B(\mathcal X) \rightarrow \mathcal B(\mathcal X)$  is a  map with range containing $\mathcal F_3(\mathcal X)$ satisfying
	\begin{equation} \label{3.1}
		\operatorname{asc}([A, B]) = \operatorname{asc}([\phi(A), \phi(B)])\quad {\rm for\ all}\ \ A, B \in \mathcal B(\mathcal X).
	\end{equation}

	{\bf Claim 1.} $A\in\mathbb FI$ if and only if
	$\phi(A)\in\mathbb FI$;
	$A\in\mathcal F_1(\mathcal X)+\mathbb FI$
	if and only if
	$\phi(A)\in\mathcal F_1(\mathcal X)+\mathbb FI$;
	and $A\in\mathcal N_1(\mathcal X)+\mathbb FI$
	if and only if
	$\phi(A)\in\mathcal N_1(\mathcal X)+\mathbb FI$.
	
	By the range assumption on $\phi$, Eq.~\eqref{3.1},
	and Propositions~\ref{FI}, \ref{Rank1} and
	\ref{Rank1N}, the claim follows.

	{\bf Claim 2.} For any
	$N_1,N_2\in\mathcal N_1(\mathcal X)+\mathbb FI$,
	\[
	N_1\in\operatorname{span}\{N_2,I\}
	\iff
	\phi(N_1)\in\operatorname{span}\{\phi(N_2),I\}.
	\]
	
	Suppose first that
	$N_1\in\operatorname{span}\{N_2,I\}$.
	Then $N_1=aN_2+bI$ for some
	$a\in\mathbb F^*$ and $b\in\mathbb F$.
	For any $S\in\mathcal N_1(\mathcal X)$,
	since $\mathcal N_1(\mathcal X)
	\subseteq\operatorname{ran}\phi$,
	there exists $T\in\mathcal B(\mathcal X)$
	such that $\phi(T)=S$.
	By Claim~1,
	$T\in\mathcal N_1(\mathcal X)+\mathbb FI$.
	Since $[N_1,T]=a[N_2,T]$,
	Eq.~\eqref{3.1} gives
	$$\operatorname{asc}([\phi(N_1),S])
		=\operatorname{asc}([N_1,T])
		=\operatorname{asc}([N_2,T])
		=\operatorname{asc}([\phi(N_2),S]).$$

	By Claim~1 and Proposition~\ref{de},
	we obtain
	$\phi(N_1)\in\operatorname{span}\{\phi(N_2),I\}$.
	
 A similar  argument  shows that $\phi(N_1)\in\operatorname{span}\{\phi(N_2),I\}$ implies
	$N_1\in\operatorname{span}\{N_2,I\}$.

{\bf Claim 3.}  	For any
$N_1,N_2\in\mathcal N_1(\mathcal X)+\mathbb FI$ with $N_1 \notin \operatorname{span}\{N_2, I\}$,
$$N_1+N_2\in\mathcal N_1(\mathcal X)+\mathbb FI
\iff
\phi(N_1)+\phi(N_2)
\in\mathcal N_1(\mathcal X)+\mathbb FI$$

Suppose that
$\phi(N_1)+\phi(N_2)\in\mathcal N_1(\mathcal X)+\mathbb FI$.
By Claims 1 and 2, Proposition~\ref{sim-scalar}
applies to $\phi(N_1),\phi(N_2)$.
Thus, by the implication (1)$\Rightarrow$(2),
there exist $C_1,C_2\in\mathcal N_1(\mathcal X)$
such that $C_j\notin\operatorname{span}\{\phi(N_i),I\}$
for all $i,j\in\{1,2\}$ and for every
$A\in\mathcal B(\mathcal X)$,
\[
\begin{aligned}
	&\operatorname{asc}([A,\phi(N_i)])\in\{2,3\},
	\quad i=1,2\\
	&\quad\Longrightarrow\quad
	\operatorname{asc}([A,C_1])\in\{2,3\}
	\ \text{or}\
	\operatorname{asc}([A,C_2])\in\{2,3\}.
\end{aligned}
\]
Since $\mathcal N_1(\mathcal X)\subseteq\operatorname{ran}\phi$,
there exist $B_1,B_2\in\mathcal B(\mathcal X)$ such that
$\phi(B_j)=C_j$ for $j=1,2$.
It follows from Claims 1-2 that
$B_j\in\mathcal N_1(\mathcal X)+\mathbb FI$ and
$B_j\notin\operatorname{span}\{N_i,I\}$
for all $i,j\in\{1,2\}$.

Let $T\in\mathcal F_3(\mathcal X)$.
Taking $A=\phi(T)$ in the above implication and
using Eq.~\eqref{3.1}, we obtain
\[
\begin{aligned}
	&\operatorname{asc}([T,N_i])\in\{2,3\},
	\quad i=1,2\\
	&\quad\Longrightarrow\quad
	\operatorname{asc}([T,B_1])\in\{2,3\}
	\ \text{or}\
	\operatorname{asc}([T,B_2])\in\{2,3\}.
\end{aligned}
\]
Therefore, $B_1,B_2$ satisfy all the conditions
in Proposition~\ref{sim-scalar}(3), applied to
$N_1,N_2$. It follows that
$N_1+N_2\in\mathcal N_1(\mathcal X)+\mathbb FI$.

By a  similar  argument,  one can show that $N_1+N_2\in\mathcal N_1(\mathcal X)+\mathbb FI$ implies  $	\phi(N_1)+\phi(N_2)
\in\mathcal N_1(\mathcal X)+\mathbb FI $. So the claim holds.

We next construct a homogeneous  map on
$\mathcal N_1(\mathcal X)$ by using the properties
established in Claims 1-2.

For every $N\in\mathcal N_1(\mathcal X)$, Claim~1 yields
\[
\phi(N)=P_N+\nu_NI,
\]
where $P_N\in\mathcal N_1(\mathcal X)$ and
$\nu_N\in\mathbb F$.

For any $N_1,N_2\in\mathcal N_1(\mathcal X)$, we have
$N_1\in\operatorname{span}\{N_2,I\}$ if and only if
$\mathbb FN_1=\mathbb FN_2$.
Indeed, if $N_1=aN_2+bI$ for some $a,b \in\mathbb F$, then $N_1-aN_2=bI$, which implies
$b=0$ and hence $\mathbb FN_1=\mathbb FN_2$. The converse is immediate.
Then, by Claim~2, we obtain
\[
\mathbb FN_1=\mathbb FN_2\iff \mathbb FP_{N_1}=\mathbb FP_{N_2}.
\]
Then, we first may define a well-defined and injective map
$\psi:\mathcal L\to\mathcal L$, where
\[
\mathcal L=\{\mathbb FN:N\in\mathcal N_1(\mathcal X)\}
\text{ and }
\psi(\mathbb FN)=\mathbb FP_N.
\]

We  show that $\psi$ is surjective.
Let $S\in\mathcal N_1(\mathcal X)$ be arbitrary.
Since $\mathcal N_1(\mathcal X)\subseteq\operatorname{ran}\phi$,
there exists $A\in\mathcal B(\mathcal X)$ such that
$\phi(A)=S$. By Claim~1, we may write
$A=N+\xi I$ for some
$N\in\mathcal N_1(\mathcal X)$ and $\xi\in\mathbb F$.
Since $N+\xi I\in\operatorname{span}\{N,I\}$,
Claim~2 yields
\[
S=\phi(N+\xi I)\in\operatorname{span}\{\phi(N),I\}=\operatorname{span}\{P_N,I\}.
\]
Since $S,P_N\in\mathcal N_1(\mathcal X)$, it follows that
$\mathbb FS=\mathbb FP_N=\psi(\mathbb FN)$.
Thus, $\psi$ is surjective.

Next, for each $\mathcal Q\in\mathcal L$, take
a nonzero operator $N_{\mathcal Q}\in\mathcal Q$
and define $$\eta:\mathcal L\to\mathcal N_1(\mathcal X), \quad
\eta(\mathcal Q)=N_{\mathcal Q}.$$
Then $\mathbb F\eta(\mathcal Q)=\mathcal Q$ for every
$\mathcal Q\in\mathcal L$.
Consequently, for every $N\in\mathcal N_1(\mathcal X)$,
there exists a unique $t_N\in\mathbb F^*$ such that
$N=t_N\eta(\mathbb FN)$.

Consequently, define
$\phi':\mathcal N_1(\mathcal X)\to
\mathcal N_1(\mathcal X)$ by
$$\phi'(N)=t_N\eta\bigl(\psi(\mathbb FN)\bigr).$$
By the definitions of $\eta$ and $\psi$, we have
$\mathbb F\phi'(N)=\psi(\mathbb FN)=\mathbb FP_N$.
Then, there exists $c_N\in\mathbb F^*$ such that
$\phi(N)=c_N\phi'(N)+\nu_NI$ and $\phi'(N) \in \mathcal N_1(\mathcal X)$.

{\bf Claim 4.} $\phi'$ is bijective and
$\phi'(\lambda N)=\lambda\phi'(N)$ for all
$N\in\mathcal N_1(\mathcal X)$ and
$\lambda\in\mathbb F^*$.

By the definition of $\eta$, we have
$N=t_N\eta(\mathbb FN)$ and
$\lambda N=t_{\lambda N}\eta(\mathbb F(\lambda N))$.
Since $\mathbb F(\lambda N)=\mathbb FN$, it follows that
$(t_{\lambda N}-\lambda t_N)\eta(\mathbb FN)=0.$ As $\eta(\mathbb FN)\neq0$, we obtain
$t_{\lambda N}=\lambda t_N$. Hence, one gets
$$
\begin{aligned}
	\phi'(\lambda N)
	&=t_{\lambda N}\eta\bigl(\psi(\mathbb F(\lambda N))\bigr)\\
	&=\lambda t_N\eta\bigl(\psi(\mathbb FN)\bigr)
	=\lambda\phi'(N).
\end{aligned}
$$

Next, suppose that $\phi'(N_1)=\phi'(N_2)$.
Then
$$
\psi(\mathbb FN_1)=\mathbb F\phi'(N_1)
=\mathbb F\phi'(N_2)=\psi(\mathbb FN_2).
$$
By the injectivity of $\psi$, we have
$\mathbb FN_1=\mathbb FN_2$.
It follows that
$$t_{N_1}\eta(\psi(\mathbb FN_1))=t_{N_2}\eta(\psi(\mathbb FN_2))
=t_{N_2}\eta(\psi(\mathbb FN_1)).$$
Since $\eta(\psi(\mathbb FN_1))\neq0$,
we obtain $t_{N_1}=t_{N_2}$, and so
$N_1=N_2$.
Thus, $\phi'$ is injective.

Finally, let $S\in\mathcal N_1(\mathcal X)$
be arbitrary.
Since $\psi$ is surjective, there exists
$N_0\in\mathcal N_1(\mathcal X)$ such that
$\psi(\mathbb FN_0)=\mathbb FS$.
By the definition of $\phi'$, we have
$
\mathbb F\phi'(N_0)=\mathbb FS.
$
Hence, $S=\lambda\phi'(N_0)$ for some
$\lambda\in\mathbb F^*$.
By the homogeneity of $\phi'$, we obtain
$S=\phi'(\lambda N_0)$.
Thus, $\phi'$ is surjective.

{\bf Claim 5.} For any $T,S\in\mathcal N_1(\mathcal X)$, we have
\[
T+S\in\mathcal N_1(\mathcal X)
\iff
\phi'(T)+\phi'(S)\in\mathcal N_1(\mathcal X).
\]

{\bf Case 1.} $T$ and $S$ are linearly dependent.

Write $S=\lambda T$ for some $\lambda\in\mathbb F^*$.
By the homogeneity of $\phi'$, we have
\[
T+S=(1+\lambda)T \text{ and }
\phi'(T)+\phi'(S)=(1+\lambda)\phi'(T).
\]
Thus, the desired equivalence holds.

{\bf Case 2.} $T$ and $S$ are linearly independent.

Then, we have
$T\notin\operatorname{span}\{S,I\}$ and
$S\notin\operatorname{span}\{T,I\}$.
By Claim~3, we obtain
\[
T+S\in\mathcal N_1(\mathcal X)+\mathbb FI
\iff
\phi(T)+\phi(S)\in\mathcal N_1(\mathcal X)+\mathbb FI.
\]

By the definition of $\phi'$, there exist
$c_T,c_S\in\mathbb F^*$ and
$\nu_T,\nu_S\in\mathbb F$ such that
\[
\phi(T)=c_T\phi'(T)+\nu_TI,\quad
\phi(S)=c_S\phi'(S)+\nu_SI.
\]
Consequently, one gets
\[
T+S\in\mathcal N_1(\mathcal X)+\mathbb FI \iff
c_T\phi'(T)+c_S\phi'(S)
\in\mathcal N_1(\mathcal X)+\mathbb FI.
\]

Since $T,S,\phi'(T),\phi'(S)\in\mathcal N_1(\mathcal X)$, we obtain
\[
T+S\in\mathcal N_1(\mathcal X)\iff
c_T\phi'(T)+c_S\phi'(S)
\in\mathcal N_1(\mathcal X).
\]

On the other hand, since $\psi$ is injective and
$\mathbb F\phi'(N)=\psi(\mathbb FN)$, we have
\[
\begin{aligned}
	&T,S\text{ are linearly independent}\Leftrightarrow \mathbb FT\neq\mathbb FS\\
	&\Leftrightarrow \psi(\mathbb FT)\neq\psi(\mathbb FS)\Leftrightarrow \mathbb F\phi'(T)\neq\mathbb F\phi'(S)\\
	&\Leftrightarrow\phi'(T),\phi'(S)\text{ are linearly independent}.
\end{aligned}
\]

Write $\phi'(T)=x\otimes f$ and
$\phi'(S)=y\otimes g$.
Then
$\phi'(T)+\phi'(S) \in \mathcal N_1(\mathcal X)$ if and only if
$\{x,y\}$  or $\{f,g\}$ is linearly dependent.
Since $c_T,c_S\neq0$, one gets
\[
c_T\phi'(T)+c_S\phi'(S)\in\mathcal N_1(\mathcal X)
\iff
\phi'(T)+\phi'(S)\in\mathcal N_1(\mathcal X).
\]
Therefore, we obtain that
\[
T+S\in\mathcal N_1(\mathcal X)
\iff
\phi'(T)+\phi'(S)\in\mathcal N_1(\mathcal X).
\]

	{\bf Claim 6.}   If $\dim\mathcal X=\infty$, then either there exists an invertible bounded linear or conjugate-linear operator $T: \mathcal{X} \to \mathcal X$ and a map $h: \mathcal N_1(\mathcal X) \to \mathbb F^*$  such that
\begin{equation}\label{4.3}
	\phi(N) = h(N) TNT^{-1} +\nu_NI\ \ {\rm for\ all}\ \ N \in \mathcal N_1(\mathcal X),
\end{equation}
or there exists an invertible bounded linear or conjugate-linear operator $T: \mathcal X^* \to \mathcal X$ and   a map $h: \mathcal N_1(\mathcal X) \to \mathbb F^*$  such that
\begin{equation}\label{5}
	\phi(N) = h(N) TN^*T^{-1}+\nu_NI\ \ {\rm for\ all}\ \ N \in \mathcal N_1(\mathcal X),
\end{equation}
and in latter case, $\mathcal X$ is reflexive;

if $\dim\mathcal X=n<\infty$, regarding $\mathcal B(\mathcal X)$ as $\mathcal M_n(\mathbb F)$,  then there exists  an invertible matrix $T\in \mathcal M_n(\mathbb F)$, an automorphism $ \tau:\mathbb{F}\rightarrow\mathbb F $ and  a map $h: \mathcal{N}_1(\mathcal{X}) \to \mathbb{F}^* $  such that either
\begin{equation}\label{6}
	\phi(N)= h(N)T[\tau(n_{ij})]T^{-1} +\nu_NI\ \ {\rm for\ all}\ \  N=[n_{ij}] \in\mathcal N_1(\mathcal{X}),
\end{equation}
or
\begin{equation}\label{7}
	\phi(N)= h(N)T[\tau(n_{ij})]^{\operatorname{tr}} T^{-1}+\nu_NI\ \ {\rm for\ all}\ \   N=[n_{ij}] \in \mathcal N_1(\mathcal X).
\end{equation}

	By Claims 4 and 5, $\phi'$ is a bijection on
	$\mathcal N_1(\mathcal X)$ satisfying
	\[
	T+S\in\mathcal N_1(\mathcal X)
	\iff
	\phi'(T)+\phi'(S)\in\mathcal N_1(\mathcal X),
	\quad T,S\in\mathcal N_1(\mathcal X).
	\]
For every $N\in\mathcal N_1(\mathcal X)$, we have
$\phi(N)=c_N\phi'(N)+\nu_NI$, $c_N\in\mathbb F^*$.
Combining this with \cite{DHB2007}, and setting
$h(N)=c_Ng(N)$, we obtain the desired forms of $\phi$.

		{\bf Claim 7.} $\phi$ has the forms in Theorem \ref{1}, and therefore, the theorem holds.

		Assume that $\dim \mathcal X=\infty$, then Eq.\eqref{4.3} or Eq.\eqref{5} holds.   Take any $ N \in \mathcal N_1(\mathcal X)$ and any  $A\in\mathcal B(\mathcal X)$ with  $A^\dagger=A$ or $A^*$. By Eq.\eqref{3.1} and Proposition \ref{p1}, one gets
		$$\operatorname{asc}([A,N]) = \operatorname{asc}([\phi(A),\phi(N)]) = \operatorname{asc}([T^{-1}\phi(A)T, N^\dagger])= \operatorname{asc}([(T^{-1}\phi(A)T)^\dagger, N]).$$
			If $A\notin\mathbb F I$, by Proposition \ref{de}, one gets  $(T^{-1}\phi(A)T)^\dagger = \lambda_A A + \beta_A I$ for some scalars $\lambda_A \in\mathbb F^*$ and $\beta_A \in \mathbb F$, and so
		$$\phi(A) = \lambda_A T A^\dagger T^{-1} + \beta_A I.$$
		If $A\in\mathbb FI$, then Claim 1 implies
	that $\phi(A)=\gamma_A I$ for some
	$\gamma_A\in\mathbb F$.
	In this case, let $\theta_A\in\mathbb F$
	be such that
	$TA^\dagger T^{-1}=\theta_A I$.
	Define functions
	$f:\mathcal B(\mathcal X)\to\mathbb F^*$
	and $g:\mathcal B(\mathcal X)\to\mathbb F$
	by
	\[
	f(A)=
	\begin{cases}
		\lambda_A,&A\notin\mathbb FI,\\
		1,&A\in\mathbb FI,
	\end{cases}
	\qquad
	g(A)=
	\begin{cases}
		\beta_A,&A\notin\mathbb FI,\\
		\gamma_A-\theta_A,&A\in\mathbb FI.
	\end{cases}
	\]
	Hence, we obtain that
	\[
	\phi(A)=f(A)TA^\dagger T^{-1}+g(A)I
	\]
	holds for all $A\in\mathcal B(\mathcal X)$.
		
		Assume that the case $\phi(A)=f(A)TA^*T^{-1}+g(A)I$ occurs, then $\mathcal X$ must be reflexive and
		$$ \operatorname{asc}([A,B]^*)=\operatorname{asc}([\phi(A),\phi(B)])=\operatorname{asc}([A,B])
		$$
		hold for all $A,B\in\mathcal B(\mathcal X)$.  Howerver, by Lemma \ref{lem2}, this case can not occur.
		
		If $\dim \mathcal X=n<\infty$, then  Eq.\eqref{6} or Eq.\eqref{7} holds. By a similar argument 
		to the infinite dimensional case, we can find suitable maps
		$f:\mathcal M_n(\mathbb{F})\to\mathbb F^*$ and $g: \mathcal M_n(\mathbb{F}) \to \mathbb{F}$  such that
		$\phi(A) = f(A) T [\tau(a_{ij})]^\dagger T^{-1} + g(A) I$ for all $A=[a_{ij}]\in \mathcal M_n(\mathbb{F}) $.
		
		Therefore, $\phi$ has the form stated in the theorem.
		
		The proof of Theorem \ref{1} is completed.
	\end{proof}

	The following is  another main result in this section which reveals that the maps $\phi $ on Banach space operators  preserving  the descent  of Lie product have the form $\phi=f\psi+gI$, where $\psi$ is a ring isomorphism or ring anti-isomorphism and $f,g$ are (non-linear) functionals.
	
	\begin{thm}\label{4}
		Assume that $\mathcal X$ is a real or complex Banach space of dimension $\geq 3$ and $\phi : \mathcal B(\mathcal X) \rightarrow \mathcal B(\mathcal X)$ is  a  map with range containing $\mathcal F_3(\mathcal X)$.
		Then $\phi$ satisfies
		$$\operatorname{desc}([A,B]) = \operatorname{desc}( [\phi(A), \phi(B)] )\quad {\rm for\ all}\ \ A, B \in {\mathcal B}(\mathcal{X})$$
		if and only if
		
		{\rm (1)} $\dim \mathcal X=\infty$, there exists an invertible bounded linear or conjugate-linear operator $T : \mathcal X \to \mathcal X$ (or $T : \mathcal X^* \to \mathcal X$), a nonlinear functional  $f: \mathcal B(\mathcal X) \to \mathbb F^*$ and  a nonlinear functional $g: \mathcal B(\mathcal{X}) \to \mathbb{F}$ such that either
		$$\phi(A) = f(A) TAT^{-1}+g(A)I\ \ {\rm for\ all} \ \ A \in \mathcal B(\mathcal X), $$ or
		$$\phi(A) = f(A) TA^*T^{-1}+g(A)I\ \ {\rm for\ all} \ \ A \in \mathcal B(\mathcal X), $$
		the last case occurs only when $\mathcal X$ is reflexive and   $\operatorname{desc}(C) = \operatorname{desc}(C^*)$ for all commutators $C\in\mathcal B(\mathcal X)$;	
		
		{\rm (2)}   $\dim \mathcal X=n<\infty$, identifying $\mathcal B(\mathcal X)$ as $\mathcal M_n(\mathbb F)$,   there exists  an invertible matrix $T\in \mathcal M_n(\mathbb F)$, an automorphism $ \tau:\mathbb{F}\rightarrow\mathbb F $, a nonlinear functional $f: \mathcal M_n(\mathbb F) \to \mathbb F^*$ and a nonlinear functional $g: \mathcal M_n(\mathbb{F}) \to \mathbb{F}$ such that either
		$$\phi(A)= f(A)TA_\tau T^{-1}+g(A)I\ \ {\rm for\ all}\ \  A\in \mathcal M_n(\mathbb F), $$
		or
		$$\phi(A)= f(A)TA_\tau^{\operatorname{tr}} T^{-1}+g(A)I\ \ {\rm for\ all}\ \   A \in \mathcal M_n(\mathbb F),$$
		where, for $A=[a_{ij}]$, $A_\tau=[\tau(a_{ij})]$ and $A^{\operatorname{tr}}$ denotes the transpose of $A$.
	\end{thm}
	
	\begin{proof} The proof of Theorem \ref{4} is  similar to that of Theorem \ref{1}  except we do not have a lemma like   Lemma \ref{lem2} to
		exclude the case of anti-isomorphism when $\dim \mathcal X=\infty$. Obviously, if $\mathcal X$ is not reflexive or, if there exists $A,B\in \mathcal B(\mathcal X)$ such that ${\rm desc} ([A^*,B^*])\not= {\rm desc}([A,B])$, then the case ``$\phi(A) = f(A) TA^*T^{-1}+g(A)I\ \ {\rm for\ all} \ \ A \in \mathcal B(\mathcal X) $" can never occur. \end{proof}
	
	\begin{remark}  In this paper we are not able to determine that whether or not the case $\phi(A) = f(A) TA^*T^{-1}+g(A)I$ for  all $ A \in \mathcal B(\mathcal X)$ is possible for descent preservers of Lie product when $\dim\mathcal X=\infty$. This connects to an open problem on Banach space theory (Ref, for instance, \cite{BM2008}):
		
		{\it Does there exist a reflexive infinite-dimensional Banach space $\mathcal X$ such that $\mathcal B(\mathcal X)=\mathbb F I+\mathcal K(\mathcal X)$, where $\mathcal K(\mathcal X)$ denotes
			the set of all compact operators in $\mathcal B(\mathcal X)$?}
		
		If the above problem has an affirmative answer, then the case ``$\dim \mathcal X=\infty$, $\phi(A) = f(A) TA^*T^{-1}+g(A)I$ for  all $ A \in \mathcal B(\mathcal X)$" in Theorem \ref{4} may occur. To see this, let $\mathcal X$ be a reflexive Banach space over the real or complex field $\mathbb F$ such that $\dim \mathcal X=\infty$ and $\mathcal B(\mathcal X)=\mathbb F I+\mathcal K(\mathcal X)$. Then, if $C\in\mathcal B(\mathcal X)$ is a commutator, one gets $C$ is compact.  This can be seen from the fact that the quotient space ${\mathcal B(\mathcal X)}/{\mathcal K(\mathcal X)}\cong \mathbb F I$. If $C$ is a commutator, say $C=[A,B]$ for some $A,B\in \mathcal B(\mathcal X)$, then $Q(C)=[Q(A),Q(B)]=0$, which implies that $C\in\mathcal K(\mathcal X)$, where $Q: \mathcal B(\mathcal X)\to {\mathcal B(\mathcal X)}/{\mathcal K(\mathcal X)}$ is the
		natural quotient map. By Proposition \ref{2.14}, we have ${\rm desc}(C)={\rm desc}(C^*)$, which entails that $\phi$ satisies $\phi(A) = f(A) TA^*T^{-1}+g(A)I$ for  all $ A \in \mathcal B(\mathcal X)$ will imply ${\rm desc}([\phi(A),\phi(B)])={\rm desc}([A,B])$ for all $A,B\in\mathcal B(\mathcal X)$.
		
	\end{remark}

		\begin{remark}
		Recall that a subalgebra (not necessarily closed under any operator topology) $\mathcal A\subseteq\mathcal B(\mathcal X)$ with $\dim \mathcal X=\infty$ is called a standard operator algebra if $\mathcal A$ contains $\mathbb FI$ and all finite-rank operators in $\mathcal B(\mathcal X)$. Let $\mathcal X,\mathcal Y$ be two infinite-dimensional Banach spaces over the real or complex  field $\mathbb F$ and $\mathcal A\subseteq\mathcal B(\mathcal X)$, $\mathcal B\subseteq\mathcal B(\mathcal Y)$ be standard operator algebras. After checking the proofs, the results like Theorem \ref{1} and Theorem \ref{4} still true for maps from $\mathcal A$ to $\mathcal B$. More precisely, we have the following
	\end{remark}

		\begin{thm}
			Let $\mathcal X, \mathcal Y$ be real or complex infinite-dimensional Banach spaces and $\mathcal A\subseteq\mathcal B(\mathcal X)$, $\mathcal B\subseteq\mathcal B(\mathcal Y)$ be standard operator algebras.
			Assume that
			$\phi : \mathcal A \rightarrow \mathcal B$ is  a  map with range containing $\mathcal F_3(\mathcal Y)$.
			Then $\phi$ satisfies
			$$\natural([A,B]) = \natural( [\phi(A), \phi(B)] )\quad {\rm for\ all}\ \ A  \in\mathcal A$$
			where $\natural\in\{\operatorname{asc}, \operatorname{desc}\}$,	if and only if there exists a nonlinear functional  $f: \mathcal A \to \mathbb F^*$, a nonlinear functional $g: \mathcal A \to \mathbb{F}$ and either
			an invertible bounded linear or conjugate-linear operator $T : \mathcal X \to \mathcal Y$
			such that
			$$\phi(A) = f(A) TAT^{-1}+g(A)I\ \ {\rm for\ all} \ \  A\in\mathcal A; $$
			or, an invertible bounded linear or conjugate-linear operator $T : \mathcal X^* \to \mathcal Y$ such that
			$$\phi(A) = f(A) TA^*T^{-1}+g(A)I\ \ {\rm for\ all} \ \ A\in\mathcal A $$
			The last case occurs only when $\mathcal X$ is reflexive and   $\natural(C) = \natural(C^*)$ for all commutators $C\in\mathcal A$.	
		\end{thm}

		The last case is possible, for instance, taking $\mathcal A=\mathcal B=\mathbb F I+\mathcal F(\mathcal X)$, where $\mathcal F(\mathcal X)$ is the set of all finite-rank operators in $\mathcal B(\mathcal X)$ with $\mathcal X$ reflexive.

	{\bf Acknowledgments.}
	This work is partially supported by  the National Natural Science Foundation of China (Grants Nos. 12571138,  12171290)  and Shanxi Scholarship Council of China (No. 2025-001).
	
	{\bf Conflict of interest.} There are no conflicts of interest.
	
	{\bf Author Contributions.}  All authors contributed to the study equally.

\end{document}